\documentclass[12pt,a4paper]{amsart}
\usepackage[a4paper,margin=1in]{geometry}
\usepackage{amsmath,amssymb,amsthm,mathtools}
\usepackage{enumitem}
\usepackage{hyperref}
\hypersetup{
  colorlinks=true,
  linkcolor=blue,
  citecolor=blue,
  urlcolor=blue
}

\newtheorem{theorem}{Theorem}[section]
\newtheorem{proposition}[theorem]{Proposition}

\newtheorem{corollary}[theorem]{Corollary}
\theoremstyle{definition}
\newtheorem{definition}[theorem]{Definition}
\newtheorem{example}[theorem]{Example}
\theoremstyle{remark}
\newtheorem{remark}[theorem]{Remark}

\theoremstyle{plain}
\newtheorem{mainthm}{Theorem}

\title{The Generalized Cayley Transform of a Closed Operator}
\author{G. Ramesh}



\begin{document}
\begin{abstract}
Let $T$ be a densely defined closed operator in a complex Hilbert space $H$
and let $\lambda$ be a nonreal point of $\rho(T)$. We study the bounded operator
\[
W_\lambda(T)=(T-\bar\lambda I)(T-\lambda I)^{-1}=I+(\lambda-\bar\lambda)(T-\lambda I)^{-1},
\]
which extends the classical Cayley transform to closed operators without any
symmetry or dissipativity assumption. We describe exactly which bounded operators
arise as such transforms, and we show that $T$ is symmetric, self-adjoint or normal
precisely when $W_\lambda(T)$ is an isometry, a unitary or a normal operator. Using
these facts, we prove that $T$ is hyponormal if and only if $W_\lambda(T)$ is hyponormal.
We obtain Putnam- and Berger--Shaw-type bounds for the self-commutator of the
resolvent of an unbounded hyponormal operator, expressed by the weighted area
$\int_{\sigma(T)}|z-\lambda|^{-4}\,dA(z)$. This quantity is finite even when
$\sigma(T)$ has infinite area. We show that both bounds are attained by a maximal
symmetric operator constructed from the unilateral shift. We also prove that a closed
hyponormal operator whose spectrum has planar measure zero is normal.
\end{abstract}

\maketitle

\section{Introduction}

Hyponormal operators form one of the best understood classes of non-normal
operators on Hilbert space (see \cite{Xia1983,MartinPutinar} for more details). For a bounded hyponormal
operator $A$, the self-commutator $[A^*,A]=A^*A-AA^*$ is positive, and its size is
controlled by the geometry of the spectrum. Putnam's inequality \cite{Putnam1970} gives
\[
\|A^*A-AA^*\|\le\frac1\pi\operatorname{Area}(\sigma(A)),
\]
and the Berger--Shaw theorem \cite{BergerShaw} shows that if $A$ is rationally
$m$-cyclic, then $[A^*,A]$ is trace class with
$\operatorname{tr}[A^*,A]\le\frac m\pi\operatorname{Area}(\sigma(A))$.
In particular, a bounded hyponormal operator whose spectrum has zero area is normal.
Stampfli \cite{Stampfli1965} obtained normality criteria of the same kind for spectra
lying on a smooth Jordan arc.

A densely defined closed operator $T$ is \emph{hyponormal} if
$D(T)\subseteq D(T^*)$ and $\|T^*x\|\le\|Tx\|$ for all $x\in D(T)$. Unbounded
hyponormal and subnormal operators occur naturally, for example as unbounded weighted
shifts, as multiplication operators on spaces of analytic functions, and as
quasinormal operators (for the bounded theory see \cite{Conway}). Their structure has been studied by Janas
\cite{Janas1989,Janas1992,Janas1994}, \^Ota and Schm\"udgen \cite{OtaSch}, Stochel and
Szafraniec \cite{StSz1,StSz2}, and Jab\l{}o\'nski, Jung and Stochel \cite{JJS}, among
others. The area estimates above, however, do not carry over to the unbounded case
in any direct way. The commutator $T^*T-TT^*$ need not be densely defined, and
$\sigma(T)$ may have infinite area, so the right-hand side of Putnam's inequality may
carry no information. We have not found Putnam- or Berger--Shaw-type estimates for
unbounded hyponormal operators, or the corresponding zero-area normality criterion,
in this literature.

\medskip
\noindent\textbf{The transform.}
For a densely defined closed operator $T$ and $\lambda\in\rho(T)\setminus\mathbb R$, define
\begin{equation}\label{eq:intro-W}
W_\lambda(T):=(T-\bar\lambda I)(T-\lambda I)^{-1}=I+(\lambda-\bar\lambda)R_\lambda(T),
\end{equation}
where $R_\lambda(T)=(T-\lambda I)^{-1}$. For symmetric $T$ and $\lambda=-i$ this is
the classical Cayley transform. For maximal dissipative operators the corresponding
transform is a contraction, and it underlies the Sz.-Nagy--Foia\c{s} functional model
\cite[Chapter~IV]{SzNF}. M\"obius transformations of closed operators and the spectral
mapping
\begin{equation}\label{eq:intro-spec}
\sigma(W_\lambda(T))=\phi_\lambda(\widehat\sigma(T)),\qquad
\phi_\lambda(z)=\frac{z-\bar\lambda}{z-\lambda},\quad \phi_\lambda(\infty)=1,
\end{equation}
have also been studied in a more general set up by  Samuelsson \cite[Section~1.2]{Samuelsson2006}. Here
$\widehat\sigma(T)=\sigma(T)\cup\{\infty\}$ when $T$ is unbounded. A different
bounded model, $T\mapsto T(I+T^*T)^{-1/2}$, was introduced by Kaufman \cite{Kaufman}.
The  transform defined in (\ref{eq:intro-W}) needs no symmetry or dissipativity: it is defined
whenever $T$ has one nonreal resolvent point. The point $\infty\in\widehat\sigma(T)$
corresponds to the spectral point $1$ of $W_\lambda(T)$, and $\phi_\lambda$ maps the
possibly unbounded set $\sigma(T)$ onto a bounded set, so area estimates make sense
on the transformed side.

Since $W_\lambda(T)$ is an affine function of $R_\lambda(T)$, every property of
$W_\lambda(T)$ that is invariant under $A\mapsto\alpha A+\beta I$ is equivalently a
property of the resolvent. For hyponormality this is the content of Janas's inverse
theorem \cite[Proposition~1(ii)]{Janas1989}. What the transform adds is
\emph{metric} structure that the resolvent does not show directly:
\begin{itemize}
\item a bounded operator $W$ is of the form $W_\lambda(T)$ if and only if
      $\operatorname{Ker}(W-I)=\{0\}=\operatorname{Ker}(W^*-I)$, and then $T$ is
      uniquely determined (Proposition~\ref{prop:range-of-transform});
\item $T$ is symmetric, self-adjoint or normal if and only if $W_\lambda(T)$ is an
      isometry, a unitary or a normal operator, respectively (Theorem~\ref{thm:normaleqvlnt}).
\end{itemize}
These two facts allow us to start from a well-understood bounded operator and
construct an unbounded operator with prescribed properties. This is how we prove that
our estimates are sharp.

\medskip
\noindent\textbf{Main results.}
The bridge between the bounded and unbounded settings is the following theorem.

\begin{mainthm}[Theorem~\ref{thm:hypoeqvlnt}, Corollary~\ref{cor:H-one-point}]\label{thm:A}
Let $T$ be a densely defined closed operator and $\lambda\in\rho(T)\setminus\mathbb R$.
The following are equivalent:
\begin{enumerate}
\item $T$ is hyponormal;
\item $R_\lambda(T)$ is hyponormal;
\item the bounded operator $W_\lambda(T)$ is hyponormal.
\end{enumerate}
In particular, hyponormality of $W_\lambda(T)$ does not depend on $\lambda$.
\end{mainthm}

The equivalence (1)$\Leftrightarrow$(2) is Janas's inverse theorem, and
(2)$\Leftrightarrow$(3) is immediate from \eqref{eq:intro-W}; we state
Theorem~\ref{thm:A} in this form because it is the bridge we use throughout.
Combined with the identity
$[W_\lambda(T)^*,W_\lambda(T)]=4(\operatorname{Im}\lambda)^2[R_\lambda(T)^*,R_\lambda(T)]$
and the spectral mapping \eqref{eq:intro-spec}, it turns the classical bounded
inequalities into estimates for the resolvent self-commutator, which is the natural
object to estimate in the unbounded case. The bounds can be written intrinsically in
terms of $\sigma(T)$ through a weighted area, which is finite for every closed $T$
with a nonreal resolvent point, whatever the size of $\sigma(T)$.

\begin{mainthm}[Putnam-type inequality; Theorem~\ref{thm:H-Putnam}, Corollary~\ref{cor:H-Putnam-intrinsic}]\label{thm:B}
Let $T$ be a closed hyponormal operator and $\lambda\in\rho(T)\setminus\mathbb R$. Then
\[
\big\|R_\lambda(T)^*R_\lambda(T)-R_\lambda(T)R_\lambda(T)^*\big\|
\le\frac{\operatorname{Area}(\phi_\lambda(\sigma(T)))}{4\pi(\operatorname{Im}\lambda)^2}
=\frac1\pi\int_{\sigma(T)}\frac{dA(z)}{|z-\lambda|^4}.
\]
\end{mainthm}

\begin{mainthm}[Berger--Shaw-type inequality; Theorem~\ref{thm:H-BS}]\label{thm:C}
If, in addition, $W_\lambda(T)$ is rationally $m$-cyclic, then
$[R_\lambda(T)^*,R_\lambda(T)]$ is trace class and
\[
\operatorname{tr}\big(R_\lambda(T)^*R_\lambda(T)-R_\lambda(T)R_\lambda(T)^*\big)
\le\frac m\pi\int_{\sigma(T)}\frac{dA(z)}{|z-\lambda|^4}.
\]
\end{mainthm}

We stress that the derivation of Theorems~\ref{thm:B} and~\ref{thm:C} is short.
They may equally be obtained by applying the theorems of Putnam and of Berger and Shaw
directly to the bounded hyponormal operator $R_\lambda(T)$, since
$\sigma(R_\lambda(T))\setminus\{0\}=\{(z-\lambda)^{-1}:z\in\sigma(T)\}$ and the map
$z\mapsto(z-\lambda)^{-1}$ has Jacobian $|z-\lambda|^{-4}$
(see Remark~\ref{rem:direct-route}). The point of these results is
not the difficulty of the proof but the estimates themselves: as far as we know they
have not been discussed for unbounded operators, they are finite even when
$\sigma(T)$ has infinite area, and they are sharp.

In Example~\ref{ex:sharp} we use Proposition~\ref{prop:range-of-transform} and
Theorem~\ref{thm:normaleqvlnt} to construct, from the unilateral shift, an unbounded maximal symmetric
(hence hyponormal and non-normal) operator $T_0$. Its spectrum is the closed upper
half-plane, so it has infinite area, and equality holds in both Theorems~\ref{thm:B} and~\ref{thm:C}.

\begin{mainthm}[Normality criteria; Theorem~\ref{thm:zero-area-unbounded}, Corollary~\ref{cor:H-finite}, Theorem~\ref{thm:H-smooth-arc}]\label{thm:D}
Let $T$ be a closed hyponormal operator. Then $T$ is normal in each of the following cases:
\begin{enumerate}
\item[(i)] $\sigma(T)$ has planar Lebesgue measure zero;
\item[(ii)] $\widehat\sigma(T)$ is finite;
\item[(iii)] $\phi_\lambda(\widehat\sigma(T))$ is contained in a smooth Jordan arc for some
           $\lambda\in\rho(T)\setminus\mathbb R$.
\end{enumerate}
\end{mainthm}

Part~(i) extends to unbounded operators the classical fact that a bounded hyponormal
operator with spectrum of zero area is normal. It applies, for example, to closed
hyponormal operators whose spectrum lies in a countable union of lines or smooth
curves, and to those with discrete spectrum. Parts~(ii) and~(iii) follow from
Stampfli's theorem without Putnam's inequality. Finally, we show that every closed
hyponormal operator $T$ satisfies
$\|(T-\nu I)^{-1}\|=1/\operatorname{dist}(\nu,\sigma(T))$ for all $\nu\in\rho(T)$
(Corollary~\ref{prop:norm-formula}). For bounded $T$ this is a classical result of Stampfli.

\medskip
We organize the paper as follows.
Section~\ref{sec:prelim} collects preliminaries, including Janas's inverse theorem and the classical
results on bounded hyponormal operators that we transfer. Section~\ref{sec:transform} develops the
basic theory of $W_\lambda(T)$: the inversion formula, the description of its range,
the spectral correspondences, and the characterizations of symmetric, self-adjoint and
normal operators. Section~\ref{sec:hyponormal} proves Theorem~\ref{thm:A} and the resolvent norm identity.
Section~\ref{sec:main} contains Theorems~\ref{thm:B}--\ref{thm:D} and the sharpness example.

\section{Preliminaries}\label{sec:prelim}
Throughout this paper, $H$ denotes a complex Hilbert space. The inner product is assumed to be linear in the first
variable. Unless otherwise stated, all operators are linear.

We write $\mathcal B(H)$ for the bounded operators on $H$ and $\mathcal K(H)$ for the ideal of compact operators. For $1\le p<\infty$, the Schatten $p$-class $\mathcal S_p(H)$ consists of those compact operators $A$ whose singular values $s_n(A)$ (the eigenvalues of $(A^*A)^{1/2}$) satisfy
\[
\|A\|_{\mathcal S_p}=\Big(\sum_n s_n(A)^p\Big)^{1/p}<\infty.
\]
See \cite{Simon2005} for more details. In particular, $\mathcal S_1(H)$ is the trace class, $\operatorname{tr}$ denotes the trace on $\mathcal S_1(H)$, and $\mathcal S_1(H)\subset\mathcal S_p(H)\subset\mathcal S_q(H)\subset\mathcal K(H)$ for $1\le p\le q<\infty$.

Let $T:D(T)\subseteq H_1\to H_2$ be a linear operator with domain $D(T)\subseteq H_1$. The operator $T$
is called \emph{densely defined} if $D(T)$ is dense in $H_1$. Its graph is
$$
G(T)=\{(x,Tx):x\in D(T)\}\subseteq H_1\times H_2.
$$
The operator $T$ is called \emph{closed} if $G(T)$ is closed in
$H_1\times H_2$. Equivalently, if $x_n\in D(T)$,
$x_n\to x$, and $Tx_n\to y$, then $x\in D(T)$ and $Tx=y$.
The class of all closed operators from $H_1$ to $H_2$ is denoted by
$\mathcal C(H_1,H_2)$; we write $\mathcal C(H)=\mathcal C(H,H)$. The range and the null space of $T$ will be denoted by $\operatorname{Ran}(T)$ and $\operatorname{Ker}(T)$, respectively.

If $T\in \mathcal C(H_1,H_2)$ is densely defined, its adjoint $T^*$ is defined as follows. A vector $y\in H_2$ belongs to $D(T^*)$ if there exists $z\in H_1$ such that
$$
\langle Tx,y\rangle=\langle x,z\rangle,
\; \text{for all}\; x\in D(T).
$$
In this case, we set $T^*y=z$. The vector $z$ is uniquely determined because $D(T)$ is dense in $H_1$.

For densely defined operators $S,T\in\mathcal C(H)$,
$$
D(S+T)=D(S)\cap D(T),\;
\text{and}\;
D(ST)=\{x\in D(T):Tx\in D(S)\}.
$$
On these domains 
\begin{align*}
(S+T)x&=Sx+Tx,\text{ for all }x\in D(S+T)\\
(ST)(x)&=S(Tx),\; \text{for all}\; x\in D(ST).
\end{align*}
For operators $S,T$ in $H$, we write $S\subseteq T$ if $D(S)\subseteq D(T)$ and $Tx=Sx$ for all $x\in D(S)$; equivalently, $G(S)\subseteq G(T)$. In this case $T$ is called an extension of $S$. A densely defined operator $T$ is called \emph{symmetric} if $T\subseteq T^*$. Equality $S=T$ means $S\subseteq T$ and $T\subseteq S$, that is, equal domains and equal action.

If $T$ is one-to-one, its inverse $T^{-1}:\operatorname{Ran}(T)\to H$ is defined by
$T^{-1}(Tx)=x$. If $T$ is closed and $\operatorname{Ran}(T)=H$, then $T^{-1}$ is bounded by the closed graph
theorem.

A densely defined closed operator $T$ is called normal if $T^*T=TT^*$, with equality understood as equality of operators including their domains; self-adjoint if $T=T^*$, and positive if $T=T^*$ and
$\langle Tx,x\rangle\geq0$ for every $x\in D(T)$.

The resolvent set of a densely defined closed operator $T$ is
$$
\rho(T)=
\left\{\lambda\in\mathbb C:
T-\lambda I:D(T)\to H\text{ is bijective and }
(T-\lambda I)^{-1}\in\mathcal B(H)
\right\},
$$
and $\sigma(T)=\mathbb C\setminus\rho(T)$. For $\lambda\in\rho(T)$ we
write
$$
R_\lambda(T):=(T-\lambda I)^{-1}.
$$
Then $\operatorname{Ran}(R_\lambda(T))=D(T)$,
and $TR_\lambda(T)=I+\lambda R_\lambda(T)
\quad\text{on }H$,
while
$$
R_\lambda(T)T=I+\lambda R_\lambda(T)
\quad\text{on }D(T).
$$
The resolvent identity is
\begin{equation}\label{eq:resolvent-identity-prelim}
R_\lambda(T)-R_\mu(T)
=(\lambda-\mu)R_\lambda(T)R_\mu(T),
\text{ for all }\lambda,\mu\in\rho(T).
\end{equation}
In particular, resolvents at different points commute.

If $T$ is densely defined and $\lambda\in\rho(T)$, then
\begin{equation}\label{eq:adjoint-resolvent-prelim}
R_\lambda(T)^*=R_{\overline\lambda}(T^*).
\end{equation}
For every densely defined closed operator $T$ one has
$\sigma(T^*)=\overline{\sigma(T)}$ (the complex conjugate of the set
$\sigma(T)$); in particular $\lambda\in\rho(T)\Rightarrow
\overline\lambda\in\rho(T^*)$. 

\subsection{M\"obius transformations on the extended plane}

For $\lambda\in\mathbb C\setminus\mathbb R$, consider
$$
\phi_\lambda(z)=\frac{z-\overline\lambda}{z-\lambda},\; \text{for all}\; z\in \mathbb C\setminus\{\lambda\}.
$$
As a M\"obius transformation of the extended complex plane
$\widehat{\mathbb C}=\mathbb C\cup\{\infty\}$, it is defined by
$$
\phi_\lambda(\lambda)=\infty,
\qquad
\phi_\lambda(\infty)=1,
$$
and its inverse is
\begin{equation}\label{eq:inverse-mobius}
\phi_\lambda^{-1}(w)
=\frac{\overline\lambda-\lambda w}{1-w},
\; \text{for all}\; w\in \mathbb{C}\setminus\{1\}.
\end{equation}
Since $\lambda\notin\mathbb R$, $\phi_\lambda$ never takes the value $1$ at
a finite point, so the point $1$ in the bounded transform corresponds to the
point at infinity for the original operator. Accordingly, for a densely
defined $T\in\mathcal C(H)$ we define the \emph{extended spectrum}
$$
\widehat{\sigma}(T)
=
\begin{cases}
\sigma(T),&T\in\mathcal{B}(H),\\[1mm]
\sigma(T)\cup\{\infty\},&T\notin\mathcal{B}(H).
\end{cases}
$$

\subsection{Hyponormal operators}

A densely defined closed operator $T$ is called \emph{hyponormal} if
$$
D(T)\subseteq D(T^*)
\quad\text{and}\quad
\|T^*x\|\leq\|Tx\|,
\;\text{for all }x\in D(T).
$$

We shall use the following inverse result for hyponormal operators,
due to Janas \cite[Proposition~1(ii)]{Janas1989}; its bounded predecessor goes back to
Stampfli \cite{Stampfli1965}.

\begin{theorem}[{Janas \cite[Proposition~1(ii)]{Janas1989}}]\label{thm:janas}
Let $A$ be a densely defined hyponormal operator in $H$. If
$\operatorname{Ker}(A)=\{0\}, \text{and}\;
\overline{\operatorname{Ran}(A)}=H,$
then $A^{-1}$, with domain $\operatorname{Ran}(A)$, is hyponormal.
In particular, if $0\in\rho(A)$, then $A^{-1}\in\mathcal B(H)$ is
hyponormal.
\end{theorem}

We next recall the results on bounded hyponormal operators which we shall
transfer to unbounded operators by means of the generalized Cayley
transform. Let $A\in \mathcal B(H)$ be hyponormal.
\begin{enumerate}[label=\textup{(\roman*)}]
\item Stampfli's resolvent growth condition \cite{Stampfli1965}:
\begin{equation}\label{eq:G1-prelim}
\|(A-\mu I)^{-1}\|
\leq
\frac{1}{\operatorname{dist}(\mu,\sigma(A))},
\qquad \mu\in\rho(A).
\end{equation}
\item Stampfli's thin-spectrum theorem \cite{Stampfli1965}: if $\sigma(A)$
is contained in a smooth Jordan arc, then $A$ is normal.
\item Putnam's area inequality \cite{Putnam1970}:
\begin{equation}\label{eq:putnam-prelim}
\|A^*A-AA^*\|
\leq
\frac{1}{\pi}\operatorname{Area}(\sigma(A)).
\end{equation}
\item The Berger--Shaw theorem \cite{BergerShaw}. A bounded operator
$A$ is called \emph{rationally $m$-cyclic} if there exist vectors
$x_1,\ldots,x_m\in H$ such that
$$
H=\overline{\operatorname{span}}
\{r(A)x_j:1\leq j\leq m,
\ r\in\operatorname{Rat}(\sigma(A))\},
$$
where $\operatorname{Rat}(\sigma(A))$ is the algebra of rational
functions having no poles on $\sigma(A)$. If $A$ is hyponormal and
rationally $m$-cyclic, then $[A^*,A]\in\mathcal S_1(H)$ and
\begin{equation}\label{eq:berger-shaw-prelim}
\operatorname{tr}[A^*,A]
\leq
\frac{m}{\pi}\operatorname{Area}(\sigma(A)).
\end{equation}
\end{enumerate}

\subsection{Fredholm and essential spectrum}

A densely defined closed operator $T$ is called \emph{Fredholm} if
$$
(i)\; \dim \operatorname{Ker}(T)<\infty,
\qquad
(ii)\; \operatorname{Ran}(T)\text{ is closed},\;
\text{and}\;
(iii)\; \dim \operatorname{Ker}(T^*)<\infty.
$$
The index of $T$ is defined by
$$
\operatorname{ind}(T)
=
\dim \operatorname{Ker}(T)-\dim \operatorname{Ker}(T^*).
$$
Equivalently, the second term is the dimension of the cokernel $\operatorname{Ran}(T)^{\bot}$. We call $T$ \emph{left Fredholm} if
$\dim \operatorname{Ker}(T)<\infty$ and $\operatorname{Ran}(T)$ is closed, and \emph{right Fredholm} if
$\operatorname{Ran}(T)$ is closed and $\dim \operatorname{Ker}(T^*)<\infty$.

The left, right, and essential spectra of $T$ are defined, respectively, by
$$
\sigma_{\mathrm{le}}(T)
=
\{\lambda \in \mathbb{C}:T-\lambda I\text{ is not left Fredholm}\},
$$
$$
\sigma_{\mathrm{re}}(T)
=
\{\lambda \in \mathbb{C}:T-\lambda I\text{ is not right Fredholm}\},
$$
and
$$
\sigma_{\mathrm{ess}}(T)
=
\{\lambda \in \mathbb{C}:T-\lambda I\text{ is not Fredholm}\}.
$$
With these definitions,
$$
\sigma_{\mathrm{ess}}(T)
=
\sigma_{\mathrm{le}}(T)\cup\sigma_{\mathrm{re}}(T).
$$

The point spectrum of $T$ is defined by
$$
\sigma_p(T)=\{\lambda\in\mathbb C:T-\lambda I\text{ is not injective}\}.
$$
and the approximate point spectrum is
$$
\sigma_{ap}(T)
=
\left\{
\nu\in\mathbb{C}:
\begin{array}{l}
\text{there exists }(y_n)\subset D(T)\text{ such that}\\
\|y_n\|=1\text{ for all }n,\quad
\|(T-\nu I)y_n\|\longrightarrow0
\end{array}
\right\}.
$$
\subsection{Borel functional calculus}
Let $T$ be a normal operator in $H$ with spectral measure $E_T$ (see
\cite[Theorem~13.33]{Rudin} or \cite[Section~5.5]{Schmudgen}). For $x,y\in H$ let
$\mu^T_{x,y}$ be the complex Borel measure $\mu^T_{x,y}(B)=\langle E_T(B)x,y\rangle$,
and write $\mu^T_x=\mu^T_{x,x}$. Let $f$ be a complex Borel function on $\sigma(T)$
and put
\[
D(f(T))=\Big\{x\in H:\int_{\sigma(T)} |f|^2\,d\mu^T_x<\infty\Big\}.
\]
For $x\in D(f(T))$ there is a unique vector $f(T)x\in H$ such that
\[
\langle f(T)x,y\rangle=\int_{\sigma(T)} f\,d\mu^T_{x,y}\qquad\text{for all } y\in H,
\]
and moreover $\|f(T)x\|^2=\int_{\sigma(T)}|f|^2\,d\mu^T_x$. The operator
$f(T)\colon D(f(T))\to H$ so defined is denoted by $\int_{\sigma(T)} f\,dE_T$; this is
the Borel functional calculus of $T$ \cite[Theorem~13.24]{Rudin},\cite[Chapter~4]{Schmudgen}.

We shall use the following standard properties
\cite[Theorem~13.24]{Rudin}, \cite[Chapter~4]{Schmudgen}. The operator $f(T)$ is
closed, densely defined and normal, and $f(T)\in\mathcal B(H)$ if and only if
$f$ is $E_T$-essentially bounded; for $f(z)=z$ we recover $f(T)=T$. If $f,g$ are
Borel functions, then $f(T)g(T)\subseteq(fg)(T)$ with
$D\big(f(T)g(T)\big)=D(g(T))\cap D\big((fg)(T)\big)$; in particular
$f(T)g(T)=(fg)(T)$ whenever $g$ is $E_T$-essentially bounded. Finally, if
$f\neq0$ $E_T$-a.e., then $f(T)$ is injective and $f(T)^{-1}=(1/f)(T)$.

We use standard notation and terminology from
\cite{Rudin,BirmanSolomyak,Schmudgen,Neerven2022}
throughout the paper.

\section{The generalized Cayley transform}\label{sec:transform}
In this section we define a generalized Cayley transform for a densely
defined closed operator and develop its basic properties.

\subsection{Definition and basic properties}

\begin{definition}
Let $T\in \mathcal C(H)$ be densely defined and let $\lambda\in\rho(T)$. Define
$$ W_\lambda(T):=(T-\overline\lambda I)(T-\lambda I)^{-1}.
$$
\end{definition}

\begin{remark}
\begin{enumerate}
\item Since $ T-\overline\lambda I =(T-\lambda I)+(\lambda-\overline\lambda)I$, we immediately obtain
\begin{equation}\label{eq:basic}
 W_\lambda(T)
 =I+(\lambda-\overline\lambda)R_\lambda(T).
\end{equation}

\item In particular, $W_\lambda(T)\in\mathcal B(H)$. If $\lambda\in\mathbb R$,
then $W_\lambda(T)=I$, so all nontrivial statements below concern
$\lambda\notin\mathbb R$.
\item Instead of assuming that $\lambda\in\rho(T)\setminus\mathbb{R}$ in the
definition of $W_{\lambda}(T)$, we may consider any
$\lambda\in\mathbb{C}\setminus\mathbb{R}$ such that
$T-\lambda I$ is injective. In this case, $T-\lambda I$ is a
bijection from $D(T)$ onto $\operatorname{Ran}(T-\lambda I)$, and
hence its inverse is well defined as an operator from
$\operatorname{Ran}(T-\lambda I)$ into $D(T)$. Consequently,
\[
  W_{\lambda}(T)
  =(T-\overline{\lambda}I)(T-\lambda I)^{-1}
\]
is a well-defined closed operator with domain
$ D(W_{\lambda}(T))=\operatorname{Ran}(T-\lambda I).$
However, it need not be densely defined or bounded, in general.
\item If $T$ is symmetric with $-i\in\rho(T)$, and if we take $\lambda =-i$, then $$W_{\lambda}(T)=(T-iI)(T+iI)^{-1}$$ is the Cayley transform of $T$. Hence  the transform $W_{\lambda}(T)$ is a generalization of the classical Cayley transform.
\end{enumerate}
\end{remark}

\begin{proposition}\label{prop:recovery}
Let $T\in \mathcal C(H)$ be densely defined and let
$\lambda\in\rho(T)\setminus\mathbb R$. Then
\begin{enumerate}
\item\label{resolventexpression} $ R_\lambda(T) =\dfrac{W_\lambda(T)-I}{\lambda-\overline\lambda}$;
 \item $D(T)=\operatorname{Ran}(W_\lambda(T)-I)$;
 \item\label{expressionforT} $T=\lambda I+ (\lambda-\overline\lambda)(W_\lambda(T)-I)^{-1}$, \\
 where $(W_\lambda(T)-I)^{-1}$ is understood as the inverse from
$\operatorname{Ran}(W_\lambda(T)-I)=D(T)$ onto $H$;
 \item\label{adjoinrelation} $W_{\lambda}(T)^*=W_{\overline{\lambda}}(T^*)$;
 \item \label{inversetransform} if $T^{-1}\in \mathcal B(H)$, then  $W_{1/\lambda}(T^{-1})=\dfrac{\lambda}{\overline{\lambda}}W_{\lambda}(T)$.
 \end{enumerate}

\end{proposition}

\begin{proof}
The first identity follows from \eqref{eq:basic}. Since
$\operatorname{Ran}(R_\lambda(T))=D(T)$, we have
\begin{equation*}
 \operatorname{Ran}(W_\lambda(T)-I) =(\lambda-\overline\lambda)\operatorname{Ran}(R_\lambda(T))=D(T).
 \end{equation*}
The expression for $(T-\lambda I)^{-1}$ in (1) gives the representation of $T$ in (\ref{expressionforT}). For (\ref{adjoinrelation}), using Equation \eqref{eq:basic}, we get
\[
W_\lambda(T)^*=I+(\overline\lambda-\lambda)R_\lambda(T)^*
=I+(\overline\lambda-\lambda)R_{\overline\lambda}(T^*)
=W_{\overline\lambda}(T^*).
\]
Next we prove (\ref{inversetransform}). As $T^{-1}$ is bounded and invertible, it follows that $1/\lambda\in\rho(T^{-1})$. Direct calculation gives
\[
W_{1/\lambda}(T^{-1})
=\left(T^{-1}-\frac1{\overline\lambda}I\right)
\left(T^{-1}-\frac1\lambda I\right)^{-1}
=\frac{\lambda}{\overline\lambda}
(T-\overline\lambda I)(T-\lambda I)^{-1}
=\frac{\lambda}{\overline\lambda}W_\lambda(T).
\]
\end{proof}

\begin{proposition}\label{prop:range-of-transform}
Let $\lambda\in\mathbb{C}\setminus\mathbb{R}$ and let $W\in\mathcal B(H)$. Then
$W=W_\lambda(T)$ for some densely defined $T\in\mathcal C(H)$ with $\lambda\in\rho(T)$ if and only if
\begin{equation}\label{eq:range-condition}
\operatorname{Ker}(W-I)=\{0\}=\operatorname{Ker}(W^*-I).
\end{equation}
In this case $T$ is unique, namely
\[
T=\lambda I+(\lambda-\bar\lambda)(W-I)^{-1},\qquad D(T)=\operatorname{Ran}(W-I).
\]
Moreover, $T\in\mathcal B(H)$ if and only if $1\in\rho(W)$; equivalently, $T$ is unbounded if and
only if $1\in\sigma(W)$.
\end{proposition}

\begin{proof}
Suppose first that $W=W_\lambda(T)$ with $T$ as stated. By \eqref{eq:basic},
$W-I=(\lambda-\bar\lambda)R_\lambda(T)$, which is injective, and
$\operatorname{Ran}(W-I)=D(T)$ is dense in $H$. Hence
$\operatorname{Ker}(W^*-I)=\operatorname{Ran}(W-I)^\perp=\{0\}$, so
\eqref{eq:range-condition} holds. Uniqueness of $T$ and the formula for $T$ follow from
Proposition~\ref{prop:recovery}(\ref{expressionforT}).

Conversely, assume \eqref{eq:range-condition} and put $A=W-I$. Then $A$ is injective and
$\operatorname{Ran}(A)$ is dense, since $\operatorname{Ran}(A)^\perp=\operatorname{Ker}(A^*)=\{0\}$.
The operator $A^{-1}\colon\operatorname{Ran}(A)\to H$ is closed, because its graph is the
image of the closed graph of $A$ under the flip $(x,y)\mapsto(y,x)$, and it is densely
defined. Hence
\[
T:=\lambda I+(\lambda-\bar\lambda)A^{-1},\qquad D(T)=\operatorname{Ran}(A),
\]
is closed and densely defined. Since $T-\lambda I=(\lambda-\bar\lambda)A^{-1}$ maps $D(T)$
bijectively onto $H$ with bounded inverse $(\lambda-\bar\lambda)^{-1}A$, we have
$\lambda\in\rho(T)$ and $R_\lambda(T)=(\lambda-\bar\lambda)^{-1}A$. By \eqref{eq:basic},
$W_\lambda(T)=I+A=W$.

Finally, $T$ is bounded if and only if $D(T)=H$, by the closed graph theorem, that is, if
and only if $A$ is onto. Since $A$ is injective, by the bounded inverse theorem this holds
if and only if $A$ is invertible in $\mathcal B(H)$, i.e.\ $1\in\rho(W)$.
\end{proof}
Next we give an example of an unbounded hyponormal operator with $-i\notin\rho(T)$,
for which the transform has to be taken at another nonreal point of $\rho(T)$.
We also list several important classes of operators whose resolvent set
contains nonreal points.
\begin{example}[An unbounded hyponormal weighted shift]\label{ex:weighted-shift}
Let $H=\ell^2(\mathbb Z)$, with its standard orthonormal basis
$\{e_n:n\in\mathbb Z\}$, and put $w_n=1+e^n$. Define the weighted shift
$S_w:H\rightarrow H$ by
\[
    S_we_n=w_ne_{n+1},\; \text{for all}\; n\in\mathbb Z,
\]
with domain
\[
    D(S_w)=\left\{(x_n)\in\ell^2(\mathbb Z):
    \sum_{n\in\mathbb Z}w_n^2|x_n|^2<\infty
    \right\}.
\]
As $C_{00}(\mathbb{Z})\subseteq D(S_{w})$ and $C_{00}(\mathbb{Z})$ is dense in
$\ell^2(\mathbb{Z})$, $S_w$ is densely defined. Let $U$ be the bilateral shift on $\ell^2({\mathbb{Z}})$ defined on the standard orthonormal basis ${\{e_n:n\in \mathbb{Z}}\}$ by
$Ue_n=e_{n+1}$, and let $D$ be the diagonal operator $De_n=w_ne_n$ on its
maximal domain $D(D)=D(S_w)$. Then $D$ is self-adjoint and $S_w=UD$ with
$U$ unitary, so $S_w$ is closed, and it is unbounded because
$w_n\to\infty$. Moreover $S_w^*=DU^*$, that is, $S_w^*e_n=w_{n-1}e_{n-1}$ with
$D(S_w^*)=\{x=(x_n)\in\ell^2(\mathbb Z):\sum_n w_{n-1}^2|x_n|^2<\infty\}$. Since
$w_{n-1}\le w_n$ for all $n$, we have $D(S_w)\subseteq D(S_w^*)$ and
\[
\|S_w^*x\|^2=\sum_{n}w_{n-1}^2|x_n|^2\le\sum_n w_n^2|x_n|^2=\|S_wx\|^2,\; \text{for all}\; x=(x_n)\in D(S_w),
\]
so $S_w$ is hyponormal.

Next, we claim that  $\rho(S_w)=\mathbb D:=\{\lambda\in\mathbb C:|\lambda|<1\}$, that is,
$\sigma(S_w)=\{\lambda\in\mathbb C:|\lambda|\ge1\}$.

The operator $S_w$ maps $D(S_w)$
bijectively onto $H$, with $S_w^{-1}e_{n+1}=w_n^{-1}e_n$ for $n\in\mathbb Z$.
Hence $S_w^{-1}\in\mathcal B(H)$ and $\|S_w^{-1}\|=\sup_n w_n^{-1}=1$, since
$w_n>1$ for all $n$ and $w_n\to1$ as $n\to-\infty$. Let $|\lambda|<1$. Then
$\|\lambda S_w^{-1}\|<1$, so $I-\lambda S_w^{-1}$ is invertible in
$\mathcal B(H)$ by the Neumann series. Since $S_w^{-1}$ maps $H$ onto
$D(S_w)$, the operator $I-\lambda S_w^{-1}$ maps $D(S_w)$ onto itself, and
$S_w-\lambda I=S_w(I-\lambda S_w^{-1})$ on $D(S_w)$. Hence
$S_w-\lambda I\colon D(S_w)\to H$ is bijective with bounded inverse
$(I-\lambda S_w^{-1})^{-1}S_w^{-1}$, that is, $\lambda\in\rho(S_w)$.

Next, let $|\lambda|>1$. Define $x=(x_n)_{n\in\mathbb Z}$ by $x_0=1$ and
$x_{n+1}=(\overline\lambda/w_n)\,x_n$ for $n\in\mathbb Z$. Then
\[
|x_n|=\frac{|\lambda|^n}{\prod_{j=0}^{n-1}w_j}\le|\lambda|^n e^{-n(n-1)/2}
\quad(n\ge1),
\qquad
|x_{-k}|=\frac{\prod_{j=1}^{k}w_{-j}}{|\lambda|^{k}}\le\frac{C}{|\lambda|^{k}}
\quad(k\ge1),
\]
where we used $w_j\ge e^j$ for $j\ge0$ and
$\prod_{j=1}^{k}w_{-j}\le C:=\prod_{j\ge1}(1+e^{-j})<\infty$. The first
estimate decays faster than any geometric sequence, even after
multiplication by $w_{n-1}\le 1+e^{n-1}$, and the second decays
geometrically because $|\lambda|>1$, while $w_{n-1}\le2$ for $n\le0$. Hence
$\sum_n w_{n-1}^2|x_n|^2<\infty$, so $x\in D(S_w^*)$, and $x\neq0$. Since
$(S_w^*x)_n=w_nx_{n+1}=\overline\lambda x_n$ for all $n$, we get
$S_w^*x=\overline\lambda x$. Therefore
$x\in\operatorname{Ker}(S_w^*-\overline\lambda I)=\operatorname{Ran}(S_w-\lambda I)^\perp$,
so $\operatorname{Ran}(S_w-\lambda I)$ is not dense and $\lambda\in\sigma(S_w)$.

By the preceding paragraph, $\rho(S_w)\subseteq\overline{\mathbb D}$.
Since $\rho(S_w)$ is open, it is contained in the interior of
$\overline{\mathbb D}$, which is $\mathbb D$. Together with the first part this gives
$\rho(S_w)=\mathbb D$. 

In particular, $-i\notin\rho(S_w)$, so the classical Cayley transform
$(S_w-iI)(S_w+iI)^{-1}$ is not defined. On the other hand,
$\lambda=i/2\in\rho(S_w)$, and hence the generalized Cayley transform
\[
    W_{i/2}(S_w)
    =(S_w+\tfrac i2I)(S_w-\tfrac i2I)^{-1}
    =I+i(S_w-\tfrac i2I)^{-1}
\]
is well defined and bounded. By Theorem~\ref{thm:hypoeqvlnt} below,
$W_{i/2}(S_w)$ is hyponormal.
\end{example}
\begin{remark}
The existence of nonreal resolvent points is guaranteed for
several important classes of operators. We recall some standard
examples.

\begin{enumerate}
    \item If $T\in\mathcal B(H)$, then
    $\{\lambda\in\mathbb C:|\lambda|>\|T\|\}
        \subseteq\rho(T).$

    \item If $T$ is self-adjoint, then
    $ \mathbb C\setminus\mathbb R\subseteq\rho(T).$

    \item If $T$ is skew-adjoint, then
    $\mathbb C\setminus i\mathbb R\subseteq\rho(T).$

    \item If $T$ is positive and self-adjoint, then
    $\mathbb C\setminus[0,\infty)\subseteq\rho(T).$

    \item If $T$ is $m$-accretive, then
    $\{\lambda\in\mathbb C:
        \operatorname{Re}\lambda<0\}\subseteq\rho(T).$

    \item If $T$ is maximal dissipative, that is, $\operatorname{Im}\langle Tx,x\rangle\ge0$ for $x\in D(T)$ and $T$ has no proper dissipative extension, then
    $\{\lambda\in\mathbb C:
        \operatorname{Im}\lambda<0\}\subseteq\rho(T).$

    \item If $T$ is a sectorial operator of angle
    $\theta<\pi$, then
    $\mathbb C\setminus\overline{\Sigma_\theta}
        \subseteq\rho(T),$ where $$\Sigma_\theta=\{z\neq0:|\arg z|<\theta\}.$$

    \item If $T$ generates a strongly continuous semigroup
    $(S(t))_{t\geq0}$ satisfying
    $$\|S(t)\|\leq Me^{\omega t},\; \text{for all}\; t\in [0,\infty),$$ then
    $\{\lambda\in\mathbb C:
        \operatorname{Re}\lambda>\omega\}
        \subseteq\rho(T).$
\end{enumerate}
We refer to \cite{Kato,ReedSimonI,Weidmann,EngelNagel,Pazy,Haase} for the relevant results.
\end{remark}

\subsection{Spectral and Fredholm correspondence}

\begin{proposition}\label{prop:factor}
Let $T\in \mathcal C(H)$ be densely defined, and let
$\lambda\in\rho(T)\setminus\mathbb{R}$. Then, for every
$\nu\in\mathbb{C}\setminus\{\lambda\}$,
\begin{equation}\label{eq:factor}
W_\lambda(T)-\phi_\lambda(\nu)I
=
\bigl(1-\phi_\lambda(\nu)\bigr)
(T-\nu I)(T-\lambda I)^{-1}.
\end{equation}
\end{proposition}

\begin{proof}
By the definition of $\phi_\lambda$,
$$
1-\phi_\lambda(\nu)
=\frac{\overline{\lambda}-\lambda}{\nu-\lambda}.
$$
In particular,
$\bigl(1-\phi_\lambda(\nu)\bigr)(\lambda-\nu)
=\lambda-\overline{\lambda}.$
Using
$$
(T-\nu I)(T-\lambda I)^{-1}
=I+(\lambda-\nu)(T-\lambda I)^{-1},
$$
we obtain
\begin{align*}
&\bigl(1-\phi_\lambda(\nu)\bigr)
(T-\nu I)(T-\lambda I)^{-1}\\
&\quad =
\bigl(1-\phi_\lambda(\nu)\bigr)I
+(\lambda-\overline{\lambda})(T-\lambda I)^{-1}\\
&\quad =
W_\lambda(T)-\phi_\lambda(\nu)I.
\end{align*}
This proves the assertion.
\end{proof}

Using Proposition~\ref{prop:factor} we can obtain many important results.
\begin{theorem}\label{thm:kernel-range}
Let $T\in \mathcal C(H)$ be  densely defined, and let
$\lambda\in\rho(T)\setminus\mathbb{R}$. For every
$\nu\in\mathbb{C}\setminus\{\lambda\}$, the following statements
hold:
\begin{enumerate}[label=\textup{(\roman*)}]
\item
\begin{equation}\label{eq:kernel-resolvent}
R_\lambda(T)\bigl(\operatorname{Ker}(T-\nu I)\bigr)
=\operatorname{Ker}(T-\nu I).
\end{equation}
In particular,
$$
\operatorname{Ker}\bigl(W_\lambda(T)-\phi_\lambda(\nu)I\bigr)
=\operatorname{Ker}(T-\nu I).
$$
\item
\begin{equation}\label{eq:range-equality}
\operatorname{Ran}\bigl(W_\lambda(T)-\phi_\lambda(\nu)I\bigr)
=\operatorname{Ran}(T-\nu I).
\end{equation}
Consequently, the range of
$W_\lambda(T)-\phi_\lambda(\nu)I$ is closed if and only if
the range of $T-\nu I$ is closed.
\end{enumerate}
\end{theorem}

\begin{proof}
(i) Suppose that $x\in\operatorname{Ker}(T-\nu I)$. Then $Tx=\nu x$, and
hence
$$
(T-\lambda I)x=(\nu-\lambda)x.
$$
It follows that
$R_\lambda(T)x=\frac{1}{\nu-\lambda}x.$
Thus
$$
R_\lambda(T)\bigl(\operatorname{Ker}(T-\nu I)\bigr)
\subseteq\operatorname{Ker}(T-\nu I).
$$
Conversely, if $x\in\operatorname{Ker}(T-\nu I)$, then
$x=R_\lambda(T)\bigl((\nu-\lambda)x\bigr),$
which gives the reverse inclusion and proves
\eqref{eq:kernel-resolvent}.

By the factorization \eqref{eq:factor}, $x\in\operatorname{Ker}\bigl(W_\lambda(T)-\phi_\lambda(\nu)I\bigr)$ if and only if $R_\lambda(T)x\in\operatorname{Ker}(T-\nu I)$, i.e.\ $x\in(T-\lambda I)\operatorname{Ker}(T-\nu I)=\operatorname{Ker}(T-\nu I)$ by \eqref{eq:kernel-resolvent}. Hence we also have
$$
\operatorname{Ker}\bigl(W_\lambda(T)-\phi_\lambda(\nu)I\bigr)
=\operatorname{Ker}(T-\nu I).
$$

(ii) Proposition \ref{prop:factor} gives
$$
W_\lambda(T)-\phi_\lambda(\nu)I
=\bigl(1-\phi_\lambda(\nu)\bigr)
(T-\nu I)R_\lambda(T).
$$
Since $1-\phi_\lambda(\nu)\ne0$, and
$\operatorname{Ran} R_\lambda(T)=D(T),$
we obtain
\begin{align*}
\operatorname{Ran}\bigl(W_\lambda(T)-\phi_\lambda(\nu)I\bigr)
&=\operatorname{Ran}\bigl((T-\nu I)R_\lambda(T)\bigr)\\
&=(T-\nu I)\bigl(\operatorname{Ran} R_\lambda(T)\bigr)\\
&=(T-\nu I)(D(T))\\
&=\operatorname{Ran}(T-\nu I).
\end{align*}
The equivalence of the closedness of the two ranges follows
immediately.
\end{proof}

\begin{corollary}\label{cor:fredholm}
Under the hypotheses of Theorem \ref{thm:kernel-range}, for every
$\nu\ne\lambda$,
$$
W_\lambda(T)-\phi_\lambda(\nu)I
\text{ is Fredholm}
\quad\Longleftrightarrow\quad
T-\nu I\text{ is Fredholm}.
$$
Moreover, whenever these operators are Fredholm,
$$
\operatorname{ind}\bigl(W_\lambda(T)-\phi_\lambda(\nu)I\bigr)
=
\operatorname{ind}(T-\nu I).
$$
\end{corollary}

\begin{proof}
By Theorem \ref{thm:kernel-range}, the two operators have the same
kernel and the same range. In particular, their nullities and the
codimensions of their ranges agree. Their ranges are closed
simultaneously. These facts give the equivalence of Fredholmness
and the equality of the Fredholm indices.
\end{proof}
\begin{theorem}\label{thm:semi-fredholm}
Let $T$ and $\lambda$ be as in Theorem~\ref{thm:kernel-range}, let $\nu\in\mathbb C\setminus\{\lambda\}$, and put $\mu=\phi_\lambda(\nu)$.
(Here upper, resp.\ lower, semi-Fredholm means left, resp.\ right, Fredholm in
the sense of Section~\ref{sec:prelim}.) Then
$$
 W_\lambda(T)-\mu I\text{ is left semi-Fredholm}
 \iff
 T-\nu I:D(T)\to H\text{ is left semi-Fredholm},
$$
and
$$
 W_\lambda(T)-\mu I\text{ is right semi-Fredholm}
 \iff
 T-\nu I:D(T)\to H\text{ is right semi-Fredholm}.
$$
In particular,

\begin{align}
\sigma_{\rm le}(W_\lambda(T))\setminus\{1\}
 &=\phi_\lambda(\sigma_{\rm le}(T)),\\
\sigma_{\rm re}(W_\lambda(T))\setminus\{1\}
 &=\phi_\lambda(\sigma_{\rm re}(T)).
\end{align}
\end{theorem}

\begin{proof}
Put $A:=T-\nu I$ and $B:=R_\lambda(T)$, so that
$W_\lambda(T)-\mu I=(1-\mu)AB$ by Proposition~\ref{prop:factor}. Since
$\operatorname{Ran}B=D(T)$,
$$
\operatorname{Ker}(AB)=B^{-1}(\operatorname{Ker}(A)),\;
\text{and}\;  \operatorname{Ran}(AB)=\operatorname{Ran}(A).
$$
As $B$ is injective and $\operatorname{Ker}(A)\subseteq D(T)=\operatorname{Ran}B$,
$$
\dim\operatorname{Ker}(AB)=\dim \operatorname{Ker}(A),
$$
and the ranges are simultaneously closed. Therefore finite-dimensionality
of the kernel and finite codimensionality of the range are preserved under
composition with $B$. The two semi-Fredholm equivalences
follow, and the spectral identities are obtained by putting
$\nu=\phi_\lambda^{-1}(\mu)$.
\end{proof}

\begin{corollary}\label{cor:essential-away}
Let $T\in \mathcal C(H)$ be densely defined and
$\lambda\in\rho(T)\setminus\mathbb R$. Then
$$
\sigma_{\text{ess}}(W_\lambda(T))\setminus\{1\}
 =\phi_\lambda(\sigma_{\text{ess}}(T)).
$$
Equivalently, for every $\mu\ne1$,
$$
\mu\in\sigma_{\text{ess}}(W_\lambda(T))
\iff
\phi_\lambda^{-1}(\mu)\in\sigma_{\text{ess}}(T).
$$
\end{corollary}

\begin{proof}
This follows from Corollary~\ref{cor:fredholm}.
\end{proof}

\begin{theorem}\label{thm:essential-one}
Let $T\in \mathcal C(H)$ be densely defined and
$\lambda\in\rho(T)\setminus\mathbb R$. Then
$$
1\in\sigma_{\text{ess}}(W_\lambda(T))
\iff
T\text{ is unbounded}.
$$
More precisely,
$$
T\text{ unbounded}
\Longrightarrow
1\in\sigma(W_\lambda(T))\setminus\sigma_p(W_\lambda(T))
\quad\text{and}
\quad
1\in\sigma_{\text{ess}}(W_\lambda(T)).
$$
If $T$ is bounded, then $1\in\rho(W_\lambda(T))$.
\end{theorem}

\begin{proof}
By the basic identity $ W_\lambda(T)-I
 =(\lambda-\overline\lambda)R_\lambda(T)$,
we have
$$
 \operatorname{Ran}(W_\lambda(T)-I)=D(T).
$$
If $T$ is unbounded, then $D(T)$ is dense in $H$, because $T$ is densely
defined. It cannot be closed in $H$: otherwise $D(T)=H$, and the closed
graph theorem would imply that $T$ is bounded. Thus
$\operatorname{Ran}(W_\lambda(T)-I)$ is dense and nonclosed. Consequently
$W_\lambda(T)-I$ is not Fredholm, so
$1\in\sigma_{\text{ess}}(W_\lambda(T))$. Also $W_\lambda(T)-I$ is injective, because
$R_\lambda(T)$ is injective; hence $1\notin\sigma_p(W_\lambda(T))$.

If $T$ is bounded, then
$$
 (W_\lambda(T)-I)^{-1}
 =\frac{1}{\lambda-\overline\lambda}(T-\lambda I)
 \in\mathcal B(H),
$$
so $1\in\rho(W_\lambda(T))$.
\end{proof}

\begin{theorem}\label{thm:essential-global}
Let $T\in \mathcal C(H)$ be densely defined and
$\lambda\in\rho(T)\setminus\mathbb R$. Assume $\phi_\lambda$ is extended to the Riemann sphere by defining $\phi_\lambda(\infty)=1$. Then
$$\sigma_{\text{ess}}(W_\lambda(T))
 =\phi_\lambda(\sigma_{\text{ess}}(T))
 \cup
 \begin{cases}
 \{1\},&T\text{ is unbounded},\\
 \varnothing,&T\text{ is bounded}.
 \end{cases}
$$
Equivalently, if
$$
 \sigma_{\text{ess}}^\infty(T)=
 \begin{cases}
 \sigma_{\text{ess}}(T)\cup\{\infty\},&T\text{ unbounded},\\
  \sigma_{\text{ess}}(T),&T\text{ bounded},
 \end{cases}
$$
then
$$\sigma_{\text{ess}}(W_\lambda(T))
 =\phi_\lambda(\sigma_{\text{ess}}^\infty(T)).
$$
\end{theorem}

\begin{proof}
The equality away from $1$ follows from Corollary~\ref{cor:essential-away}.
The status of $1$ follows from Theorem~\ref{thm:essential-one}. Since
$\phi_\lambda(\infty)=1$, the second formulation is just a reformulation of
the first.
\end{proof}

\begin{corollary}\label{cor:selfadjoint-essential}
If $T=T^*$ and $\lambda=i$, then $W_i(T)$ is unitary and
$$
\sigma_{\text{ess}}(W_i(T))
 =\phi_i(\sigma_{\text{ess}}(T))
 \cup
 \begin{cases}
 \{1\},&T\text{ is unbounded},\\
 \varnothing,&T\text{ is bounded}.
 \end{cases}
$$
In particular, if $T$ is self-adjoint with compact resolvent and is
unbounded, then
$$\sigma_{\text{ess}}(W_i(T))=\{1\}.
$$
\end{corollary}

\begin{proof}
By Theorem~\ref{thm:normaleqvlnt}(\ref{selfadjunitary}) below, $W_i(T)$ is
unitary. The first formula follows from Theorem~\ref{thm:essential-global}. If $T$ has compact
resolvent, then $\sigma_{\text{ess}}(T)=\varnothing$, and the second formula follows.
\end{proof}

\begin{remark}
The appearance of $1$ in the unbounded case has a geometric interpretation:
it is the image of the point at infinity under the extended M\"obius map. Thus
the bounded operator $W_\lambda(T)$ records not only the finite essential
spectrum of $T$, but also the unboundedness of $T$ through the essential
spectral point $1$.
\end{remark}

We now turn to the spectrum itself, using the extended spectrum
$\widehat\sigma(T)$ introduced in Section~\ref{sec:prelim}.

\begin{proposition}\label{prop:spectrum}
Let $T\in \mathcal C(H)$ be densely defined and
$\lambda\in\rho(T)\setminus\mathbb R$. Then
\begin{equation}\label{eq:projective-spectrum}
\sigma(W_\lambda(T))
=
\phi_\lambda\bigl(\widehat{\sigma}(T)\bigr).
\end{equation}
Moreover,
$$
1\in\sigma(W_\lambda(T))
\quad\Longleftrightarrow\quad
T\text{ is unbounded}.
$$
\end{proposition}

\begin{proof}
Since
$W_\lambda(T)=I+(\lambda-\overline{\lambda})R_\lambda(T),$
we have
$\sigma(W_\lambda(T))
=
1+(\lambda-\overline{\lambda})\sigma(R_\lambda(T)).
$
For a closed operator with $\lambda\in\rho(T)$,
$
\sigma(R_\lambda(T))\setminus\{0\}
=
\left\{\frac1{z-\lambda}:z\in\sigma(T)\right\}.
$
Indeed, for $z\neq\lambda$ one has
$(T-zI)R_\lambda(T)=(\lambda-z)\bigl(R_\lambda(T)-\tfrac1{z-\lambda}I\bigr)$,
and the bounded operator $(T-zI)R_\lambda(T)$ is invertible in
$\mathcal B(H)$ if and only if $T-zI:D(T)\to H$ is bijective with bounded
inverse, that is, if and only if $z\in\rho(T)$.
Moreover, $0\in\sigma(R_\lambda(T))$ precisely when
$R_\lambda(T)$ is not onto $H$, equivalently when
$D(T)\neq H$, equivalently when $T$ is unbounded.
The assertion follows from
$$
1+\frac{\lambda-\overline{\lambda}}{z-\lambda}
=
\frac{z-\overline{\lambda}}{z-\lambda}
=\phi_\lambda(z),
$$
and from $\phi_\lambda(\infty)=1$.
\end{proof}

\begin{remark}
Proposition~\ref{prop:spectrum} is the special case $\phi=\phi_\lambda$ of the
spectral mapping property $\phi(\widehat\sigma(a))=\widehat\sigma(\phi(a))$ for
M\"obius transformations of closed operators discussed in
\cite[Section~1.2]{Samuelsson2006}, where the extended spectrum
$\widehat\sigma$ is also used; we include a proof for completeness.
\end{remark}

\begin{corollary}\label{cor:spectral-mapping}
Let $T\in \mathcal C(H)$ be  densely defined, and let
$\lambda\in\rho(T)\setminus\mathbb{R}$. Then
\begin{equation}\label{eq:spectral-mapping}
\sigma\bigl(W_\lambda(T)\bigr)
=
\phi_\lambda\bigl(\sigma(T)\bigr)
\cup
\begin{cases}
\{1\},&\text{if $T$ is unbounded},\\
\varnothing,&\text{if $T$ is bounded}.
\end{cases}
\end{equation}
\end{corollary}

\begin{proof}
This follows immediately from Proposition~\ref{prop:spectrum} and the definition of $\widehat{\sigma}(T)$.
\end{proof}

For the approximate point spectrum, which was defined in
Section~\ref{sec:prelim}, the same correspondence holds.

\begin{theorem}\label{thm:approx-spectral-mapping}
Let $T\in \mathcal C(H)$ be densely defined, and let
$\lambda\in\rho(T)\setminus\mathbb{R}$. Then
\begin{equation}\label{eq:approx-spectral-mapping}
\sigma_{ap}\bigl(W_\lambda(T)\bigr)
=
\phi_\lambda\bigl(\sigma_{ap}(T)\bigr)
\cup
\begin{cases}
\{1\},&\text{if $T$ is unbounded},\\
\varnothing,&\text{if $T$ is bounded}.
\end{cases}
\end{equation}
\end{theorem}

\begin{proof}
We first consider $\mu\ne1$, and set
$$
\nu=\phi_\lambda^{-1}(\mu)
=\frac{\overline{\lambda}-\lambda\mu}{1-\mu}.
$$
By Proposition \ref{prop:factor},
$$
W_\lambda(T)-\mu I
=(1-\mu)(T-\nu I)R_\lambda(T).
$$
We show that
\begin{equation}\label{eq:approx-equivalence}
\mu\in\sigma_{ap}\bigl(W_\lambda(T)\bigr)
\quad\Longleftrightarrow\quad
\nu\in\sigma_{ap}(T).
\end{equation}

Suppose first that
$\mu\in\sigma_{ap}(W_\lambda(T))$. There is a sequence
$(x_n)\subset H$ with $\|x_n\|=1$ such that
$$
\|(W_\lambda(T)-\mu I)x_n\|\longrightarrow0.
$$
Put
$y_n=R_\lambda(T)x_n.$
Then $y_n\in D(T)$, and
$$
\|(T-\nu I)y_n\|
=\frac{1}{|1-\mu|}
\|(W_\lambda(T)-\mu I)x_n\|
\longrightarrow0.
$$
We also have
$$
x_n=(T-\lambda I)y_n
=(T-\nu I)y_n+(\nu-\lambda)y_n.
$$
Consequently,
$$
1=\|x_n\|
\leq \|(T-\nu I)y_n\|
+|\nu-\lambda|\|y_n\|.
$$
Since $\nu\ne\lambda$, this inequality shows that
$\|y_n\|$ is bounded away from zero for all sufficiently large
$n$. Moreover,
$\|y_n\|\leq\|R_\lambda(T)\|,$
so the sequence $(y_n)$ is also bounded. In particular,
$$
\left\|\left(T-\nu I\right)
\frac{y_n}{\|y_n\|}\right\|
\longrightarrow0.
$$
After discarding finitely many terms, the vectors
$y_n/\|y_n\|$ are well defined and have norm one. Hence
$\nu\in\sigma_{ap}(T)$.

Conversely, suppose that $\nu\in\sigma_{ap}(T)$. Choose a sequence
$(y_n)\subset D(T)$ with $\|y_n\|=1$ such that
$$\|(T-\nu I)y_n\|\longrightarrow0.
$$
Since
$(T-\lambda I)y_n
=(T-\nu I)y_n+(\nu-\lambda)y_n,$
we have
$$
\|(T-\lambda I)y_n\|
\geq |\nu-\lambda|-\|(T-\nu I)y_n\|.
$$
Thus the sequence
$\bigl(\|(T-\lambda I)y_n\|\bigr)$ is bounded away from zero
for all sufficiently large $n$. Define
$$
x_n=
\frac{(T-\lambda I)y_n}
{\|(T-\lambda I)y_n\|}.
$$
Then $\|x_n\|=1$, and
$$
R_\lambda(T)x_n
=\frac{y_n}{\|(T-\lambda I)y_n\|}.
$$
Using Proposition (\ref{prop:factor}), we obtain
\begin{align*}
\|(W_\lambda(T)-\mu I)x_n\|
&=
\frac{|1-\mu|\|(T-\nu I)y_n\|}
{\|(T-\lambda I)y_n\|}\\
&\longrightarrow0.
\end{align*}
Therefore $\mu\in\sigma_{ap}(W_\lambda(T))$, proving
\eqref{eq:approx-equivalence}.

It remains to consider $\mu=1$. Since
$$
W_\lambda(T)-I
=(\lambda-\overline{\lambda})R_\lambda(T),
$$
we have
$$
1\in\sigma_{ap}(W_\lambda(T))
\quad\Longleftrightarrow\quad
0\in\sigma_{ap}(R_\lambda(T)).
$$
The operator $R_\lambda(T)$ is bounded and injective. A
bounded operator is bounded below if and only if its range is
closed and injective. Since
$\operatorname{Ran} R_\lambda(T)=D(T),
$
we see that $R_\lambda(T)$ is bounded below if and only if
$D(T)$ is closed. The domain $D(T)$ is dense, so it is
closed if and only if $D(T)=H$. By the closed graph theorem,
this is equivalent to boundedness of $T$.

It follows that
$$
1\in\sigma_{ap}(W_\lambda(T))
\quad\Longleftrightarrow\quad
T\text{ is unbounded}.
$$
Together with \eqref{eq:approx-equivalence}, this proves
\eqref{eq:approx-spectral-mapping}.
\end{proof}

\begin{remark}
For an unbounded closed densely defined operator $T$, the point
$1$ belongs to both the spectrum and the approximate point
spectrum of $W_\lambda(T)$. It is not an eigenvalue, since
$R_\lambda(T)$ is injective. Thus $1$ is an approximate
spectral value arising from the fact that $D(T)$ is a proper
dense, nonclosed subspace of $H$.
\end{remark}

\begin{theorem}\label{theorem:point}
Let $T\in \mathcal C(H)$ be densely defined and let
$\lambda\in\rho(T)\setminus\mathbb R$. Then
$$
 \sigma_p(W_\lambda(T))
 =\phi_\lambda(\sigma_p(T)).
$$
In particular, $1\notin\sigma_p(W_\lambda(T))$.
\end{theorem}

\begin{proof}
Let $\nu\in\sigma_p(T)$. Choose $x\in D(T)\setminus\{0\}$ with
$Tx=\nu x$. Since $\lambda\in\rho(T)$, $\nu\neq\lambda$, we have
$$
 R_\lambda(T)x=\frac1{\nu-\lambda}x.
$$
Therefore by Proposition \ref{prop:factor}, we get
$$
 W_\lambda(T)x
 =\frac{\nu-\overline\lambda}{\nu-\lambda}x
 =\phi_\lambda(\nu)x.
$$
Thus $\phi_\lambda(\sigma_p(T))  \subseteq\sigma_p(W_\lambda(T)).$

Conversely, let $\mu\in\sigma_p(W_\lambda(T))$. There exists  $x\neq0$ with $W_\lambda(T)x=\mu x$. Since $W_\lambda(T)-I$ is a nonzero
scalar multiple of the injective operator $R_\lambda(T)$, we have
$\mu\neq1$. Set $\nu=\phi_\lambda^{-1}(\mu)$.
By Proposition~\ref{prop:factor},
$ (T-\nu I)R_\lambda(T)x=0.$ Since $R_\lambda(T)x\neq0$, we obtain $R_\lambda(T)x\in\operatorname{Ker}(T-\nu I)$. Moreover, the equation $W_\lambda(T)x=\mu x$ and
\eqref{eq:basic} imply
$$
 R_\lambda(T)x
 =\frac{\mu-1}{\lambda-\overline\lambda}x.
$$
The scalar on the right is nonzero. Hence $x$ itself is an eigenvector
of $T$ for the eigenvalue $\nu$. Therefore
$\nu\in\sigma_p(T)$ and $\mu=\phi_\lambda(\nu)$. This completes the proof.
\end{proof}

\subsection{Dependence on the parameter and perturbations}

\begin{remark}\label{prop:parameter}
Let $T\in\mathcal C(H)$ be densely defined and let
$\lambda,\mu\in\rho(T)\setminus\mathbb R$. Then $W_\lambda(T)$ and $W_\mu(T)$
commute, by \eqref{eq:basic} and the resolvent identity
\eqref{eq:resolvent-identity-prelim}. Moreover, the resolvent identity gives
\begin{equation*}
R_\mu(T)=R_\lambda(T)\bigl(I-(\mu-\lambda)R_\lambda(T)\bigr)^{-1},
\end{equation*}
where
$I-(\mu-\lambda)R_\lambda(T)=(T-\mu I)R_\lambda(T)$ is invertible in
$\mathcal B(H)$. Hence $$W_\mu(T)=I+(\mu-\overline\mu)R_\mu(T)$$ is a rational
function of $W_\lambda(T)$, and a direct computation shows that
\[
W_\mu(T)=(\phi_\mu\circ\phi_\lambda^{-1})\bigl(W_\lambda(T)\bigr).
\]
Thus changing the parameter amounts to a M\"obius change of variable.
\end{remark}
The transform preserves resolvent-difference ideals exactly.

\begin{proposition}\label{prop:schatten}
Let $S$ and $T$ be densely defined closed operators and suppose
$$
 \lambda\in\rho(S)\cap\rho(T)\setminus\mathbb R.
$$
Then
$$ W_\lambda(T)-W_\lambda(S)
 =
 (\lambda-\overline\lambda)
 \bigl(R_\lambda(T)-R_\lambda(S)\bigr).
$$
Consequently,
$$
 R_\lambda(T)-R_\lambda(S)\in\mathcal K(H)
 \quad\Longleftrightarrow\quad
 W_\lambda(T)-W_\lambda(S)\in\mathcal K(H).
$$
Further, for $1\le p<\infty$,
$$
 R_\lambda(T)-R_\lambda(S)\in\mathcal S_p(H)
 \quad\Longleftrightarrow\quad
 W_\lambda(T)-W_\lambda(S)\in\mathcal S_p(H),
$$
and
$$ \|W_\lambda(T)-W_\lambda(S)\|_{\mathcal S_p}
 =
 2|\operatorname{Im}\lambda|\,
 \|R_\lambda(T)-R_\lambda(S)\|_{\mathcal S_p}.
$$
\end{proposition}

\begin{proof}
The proof follows by \eqref{eq:basic}. 
\end{proof}

\subsection{Normal, self-adjoint and symmetric operators}
In this subsection we show that the generalized Cayley transform maps normal
operators to normal operators, self-adjoint operators to unitaries and
symmetric operators to isometries, and that each of these correspondences is
an equivalence.

\begin{theorem}\label{thm:normal}
Let $T\in \mathcal C(H)$ be normal and let
$\lambda\in\rho(T)\setminus\mathbb R$. Then
$$W_\lambda(T)=\phi_\lambda(T)
$$
in the Borel functional calculus, and $W_\lambda(T)$ is bounded and normal.
Its spectrum is given by Proposition~\ref{prop:spectrum}.
\end{theorem}

\begin{proof}
Write $\phi_\lambda=fg$ with $f(z)=z-\overline\lambda$ for all $z\in \mathbb{C}$ and $g(z)=(z-\lambda)^{-1}$ for all $z\in \mathbb{C}\setminus {\{\lambda}\}$. Since $\lambda\in\rho(T)$, we have $|z-\lambda|\ge\operatorname{dist}(\lambda,\sigma(T))>0$ on $\sigma(T)$, so $g$ is bounded on $\sigma(T)$, and $\phi_\lambda(z)=1+(\lambda-\overline\lambda)g(z)$ is bounded as well. By the multiplicativity of the Borel functional calculus, $f(T)g(T)=(fg)(T)$ with equal domains, that is,
$$
 \phi_\lambda(T)
 =(T-\overline\lambda I)(T-\lambda I)^{-1}
 =W_\lambda(T).
$$
Since $T$ is normal, every bounded Borel function of $T$ is normal, hence
$W_\lambda(T)$ is normal.
\end{proof}

Let $T$ be normal and let $E_T$ be its spectral measure. The bounded model
has the spectral representation
\begin{equation}\label{eq:spectral-int}
 W_\lambda(T)
 =\int_{\sigma(T)}
 \frac{z-\overline\lambda}{z-\lambda}\,dE_T(z).
\end{equation}

Let $E_W$ denote the spectral measure of $W_\lambda(T)$.

\begin{proposition}\label{prop:spectral-measure}
For every Borel set $B\subseteq\mathbb C$,
\begin{equation*}
 E_W(B)=E_T\bigl(\phi_\lambda^{-1}(B)\bigr).
\end{equation*}
\end{proposition}

\begin{proof}
This is the standard transformation rule for spectral measures under a
bounded Borel function. Since
$W_\lambda(T)=\phi_\lambda(T)$, the spectral projection of
$W_\lambda(T)$ corresponding to $B$ is the spectral projection of $T$
corresponding to $\phi_\lambda^{-1}(B)$.
\end{proof}

Because $\phi_\lambda$ is one-to-one on
$\mathbb C\setminus\{\lambda\}$, the spectral variable can be recovered
away from $1$. More precisely, for every bounded Borel function
$f$ on $\sigma(T)$, the composition $f\circ\phi_\lambda^{-1}$ is defined on
$\phi_\lambda(\sigma(T))$. If $T$ is unbounded, then $1$ may belong to
$\sigma(W_\lambda(T))$, but $E_W(\{1\})=E_T(\phi_\lambda^{-1}(\{1\}))=E_T(\varnothing)=0$, because $\phi_\lambda$ does not take the value $1$ on $\mathbb C\setminus\{\lambda\}$. The composition may therefore
be extended arbitrarily at $1$, without affecting the spectral integral, and
we obtain
\begin{equation}\label{eq:fc}
 f(T)=(f\circ\phi_\lambda^{-1})(W_\lambda(T)).
\end{equation}
Conversely, for every bounded Borel function $g$ on
$\sigma(W_\lambda(T))$,
$$
 g(W_\lambda(T))=(g\circ\phi_\lambda)(T).
$$

The inverse transform itself is unbounded at $w=1$. Thus its use requires
the unbounded Borel functional calculus.

\begin{proposition}\label{prop:recover-normal}
Let $T$ be normal and let $E_W$ be the spectral measure of
$W_\lambda(T)$. Then
\begin{align*}
T&=
 \int_{\sigma(W_\lambda(T))}
 \frac{\overline\lambda-\lambda w}{1-w}\,dE_W(w),\\
\intertext{with domain}
 D(T)&=
 \left\{
 x\in H:
 \int_{\sigma(W_\lambda(T))}
 \left|
 \frac{\overline\lambda-\lambda w}{1-w}
 \right|^2
 \,d\mu_x^W(w)<\infty
 \right\},
\end{align*}
where
$$
 \mu_x^W(B)=\langle E_W(B)x,x \rangle.
$$
\end{proposition}

\begin{proof}
The inverse M\"obius function
$ \psi(w):=\frac{\overline\lambda-\lambda w}{1-w}$ satisfies $\psi(\phi_\lambda(z))=z$. Applying the unbounded Borel
functional calculus to the spectral representation of $W_\lambda(T)$
gives the asserted representation of $T$ and its natural domain.
\end{proof}

The transform gives a particularly simple characterization of normality,
self-adjointness and symmetric operators.
\begin{theorem}\label{thm:normaleqvlnt}
Let $T\in\mathcal C(H)$ be densely defined and let
$\lambda\in\rho(T)\setminus\mathbb R$. Then
\begin{enumerate}
\item \label{selfadjunitary} $T=T^*
\quad\Longleftrightarrow\quad
W_\lambda(T)\text{ is unitary}.$
If $T=T^*$, then $\overline{\lambda}\in\rho(T)$ and
$$W_\lambda(T)^{-1}=W_\lambda(T)^*=(T-\lambda I)(T-\overline{\lambda}I)^{-1}.$$

\item\label{normalnormal} $T\text{ is normal}\quad\Longleftrightarrow\quad
W_\lambda(T)\text{ is normal}$.

\item\label{symisometry} $T\text{ is symmetric}\quad\Longleftrightarrow\quad
W_\lambda(T)\text{ is an isometry}$. In this case $T$ is maximal symmetric,
since $\operatorname{Ran}(T-\lambda I)=H$.
\end{enumerate}
\end{theorem}

\begin{proof}
We first recall that
\begin{equation*}
W_\lambda(T)
=
I+(\lambda-\overline{\lambda})(T-\lambda I)^{-1}.
\end{equation*}

Proof of (\ref{selfadjunitary}): Suppose first that $T=T^*$. By the
spectral theorem, $W_\lambda(T)=\phi_\lambda(T)$, and since
$|\phi_\lambda(t)|=1$ for every $t\in\mathbb R$, the operator
$W_\lambda(T)$ is unitary. Moreover, $\sigma(T)\subseteq\mathbb R$, so
$\overline\lambda\in\rho(T)$, and
$W_\lambda(T)^{-1}=W_\lambda(T)^*=W_{\overline\lambda}(T)$ by
Proposition~\ref{prop:recovery}(\ref{adjoinrelation}).

Conversely, suppose that $W:=W_\lambda(T)$ is unitary. Since $W-I$ is injective, $1\notin\sigma_p(W)$, i.e.\ $E_W(\{1\})=0$. The formula in Proposition \ref{prop:recovery} gives
\[
T=\lambda I+(\lambda-\overline\lambda)(W-I)^{-1},
\]
with domain $\operatorname{Ran}(W-I)$. Write $\lambda=a+ib$,
$b\ne0$. For $w\in\mathbb T\setminus\{1\}$, the scalar function
\[
f(w)=\lambda+\frac{2ib}{w-1}
\]
is real-valued (using $\overline w=w^{-1}$). The spectral theorem for
the unitary $W$ therefore shows that the operator defined by $f(W)$,
on its natural domain, is self-adjoint. This operator is exactly the
recovered operator $T$. Thus $T=T^*$.

\noindent
Proof of (\ref{normalnormal}): 

Suppose first that $T$ is normal. Then $W_\lambda(T)=\phi_\lambda(T)$ by the bounded Borel functional calculus. Hence $W_\lambda(T)$ is normal.

Conversely, suppose that $W_\lambda(T)$ is normal. By (\ref{resolventexpression}) of Proposition \ref{prop:recovery},
$$
(T-\lambda I)^{-1}
=
\frac{1}{\lambda-\overline{\lambda}}
\bigl(W_\lambda(T)-I\bigr).
$$
Thus $R_{\lambda}(T):=(T-\lambda I)^{-1}$ is normal.

The operator $R:=R_{\lambda}(T)$ is bounded, normal and injective, and
$\operatorname{Ran}R=D(T)$. Let $E_R$ be its spectral measure. Injectivity gives
$E_R(\{0\})=0$, so the Borel function $h(z)=1/z$ defines a closed normal
operator $h(R)$ with natural domain
$$\{x\in H:\int|z|^{-2}\,d\mu^R_x(z)<\infty\}=\operatorname{Ran}R,$$ and
$h(R)=R^{-1}$. Thus $R^{-1}=T-\lambda I$ is normal, being a Borel function
of a normal operator. Since $T=\lambda I+R^{-1}$, it follows that $T$ is
normal.

Thus
$T\text{ is normal}
\quad\Longleftrightarrow\quad
W_\lambda(T)\text{ is normal}.$

Proof of (\ref{symisometry}): Suppose first that $T$ is symmetric. For $x\in H$, put
$y=(T-\lambda I)^{-1}x.$ Then $y\in D(T)$ and
$x=(T-\lambda I)y.$ Furthermore,
$W_\lambda(T)x=(T-\overline{\lambda}I)y$.
Since $T$ is symmetric, $\langle Ty,y\rangle\in\mathbb R.$
Consequently,
$$
\|(T-\lambda I)y\|^2
=
\|Ty\|^2
-2\operatorname{Re}
\bigl(\overline{\lambda}\langle Ty,y\rangle\bigr)
+|\lambda|^2\|y\|^2,
$$
while
$$
\|(T-\overline{\lambda}I)y\|^2
=
\|Ty\|^2
-2\operatorname{Re}
\bigl(\lambda\langle Ty,y\rangle\bigr)
+|\lambda|^2\|y\|^2.
$$
These quantities are equal because
$\langle Ty,y\rangle$ is real. Hence
$$
\|W_\lambda(T)x\|
=
\|x\|,
\text{ for all } x\in H.
$$
Thus $W_\lambda(T)$ is an isometry.

Conversely, suppose that $W_\lambda(T)$ is an isometry. For
$y\in D(T)$, put $x=(T-\lambda I)y.$ Then
$W_\lambda(T)x=(T-\overline{\lambda}I)y.$ Since $W_\lambda(T)$ is an isometry,
$$
\|(T-\overline{\lambda}I)y\|
=
\|(T-\lambda I)y\|,
\text{ for all } y\in D(T).
$$
Expanding the squared norms gives
$4\operatorname{Im}\lambda\,
\operatorname{Im}\langle Ty,y\rangle=0.$ Since $\lambda\notin\mathbb R$,
$\operatorname{Im}\langle Ty,y\rangle=0,\text{ for all } y\in D(T).
$ Thus $\langle Ty,y\rangle\in\mathbb R,\text{ for all } y\in D(T).
$ By the polarization identity, we get
$$
\langle Tx,y\rangle
=
\langle x,Ty\rangle,
\text{ for all } x,y\in D(T).
$$
Therefore $T\subseteq T^*$, that is, $T$ is symmetric. This completes the proof.
\end{proof}
\subsection{Advantages of the generalized Cayley transform over the resolvent}\label{subsec:advantages}

Since
\[
W_\lambda(T)=I+(\lambda-\overline\lambda)R_\lambda(T)
\quad\text{and}\quad
[W_\lambda(T)^*,W_\lambda(T)]=|\lambda-\overline\lambda|^2\,[R_\lambda(T)^*,R_\lambda(T)],
\]
purely spectral statements and statements about self-commutators, such as
hyponormality and the estimates of Section~\ref{sec:main}, can be phrased equally
well in terms of $R_\lambda(T)$. The generalized Cayley transform, however,
carries metric and geometric information that the resolvent does not. Throughout
this subsection let $\lambda=a+ib$ with $b>0$.

\begin{enumerate}[label=\textup{(\arabic*)}]
\item \textbf{Geometry of the spectrum.} The M\"obius map $\phi_\lambda$ sends
$\mathbb{R}$ onto $\mathbb{T}\setminus\{1\}$, the lower half-plane onto
$\mathbb{D}$, the upper half-plane onto the exterior of $\overline{\mathbb{D}}$,
and $\infty$ to $1$. Hence the position of $\widehat\sigma(T)$ relative to
$\mathbb{R}\cup\{\infty\}$ can be read off from the position of
$\sigma(W_\lambda(T))$ relative to the unit circle. The map
$z\mapsto(z-\lambda)^{-1}$, which relates $\sigma(T)$ to $\sigma(R_\lambda(T))$,
sends $\mathbb{R}$ onto a circle through $0$ that depends on $\lambda$, so no
such normalization is available for the resolvent.

\item \textbf{Dissipativity and contractivity.} For $y\in D(T)$,
\[
\|(T-\overline\lambda I)y\|^2-\|(T-\lambda I)y\|^2
=4b\,\operatorname{Im}\langle Ty,y\rangle .
\]
Since $\operatorname{Ran}(T-\lambda I)=H$, it follows that $W_\lambda(T)$ is a
contraction if and only if $\operatorname{Im}\langle Ty,y\rangle\le 0$ for all
$y\in D(T)$. In that case $-T$ is maximal dissipative, because
$-\lambda\in\rho(-T)$ and $\operatorname{Im}(-\lambda)<0$
\textup{(}cf.~\cite[Chapter~IV]{SzNF}\textup{)}. Consequently, the dilation theory
of Sz.-Nagy and Foia\c{s}, the von Neumann inequality and the
$H^\infty$-functional calculus become available for such $T$ through
$W_\lambda(T)$. The resolvent has no comparable contractive normalization.

\item \textbf{Gap metric.}  The gap between two densely defined closed operators $S$ and $T$ is given by
$\widehat\delta(T,S)=\|P_{G(T)}-P_{G(S)}\|$, where $P_{G(T)}$ is the orthogonal projection of
$H\oplus H$ onto $G(T)$. For $\lambda=i$ the unitary
$J(x,y)=\tfrac{1}{\sqrt2}(y-ix,\,y+ix)$ on $H\oplus H$, which does not depend
on $T$, maps $G(T)$ onto $G(W_i(T))$. Hence
$\widehat\delta(T,S)=\widehat\delta(W_i(T),W_i(S))$ for all densely defined
$T,S\in\mathcal C(H)$ with $i\in\rho(T)\cap\rho(S)$. So the gap between unbounded
operators equals the gap between bounded ones. No such identity holds for the
resolvents in general. When $T$ and $S$ are self-adjoint, $W_i(T)$ and $W_i(S)$
are unitary, $$P_{G(W_i(T))}=\tfrac12\begin{pmatrix}I&W_i(T)^*\\ W_i(T)&I\end{pmatrix},$$
and one recovers the classical formula
$\widehat\delta(T,S)=\tfrac12\|W_i(T)-W_i(S)\|=\|(T-iI)^{-1}-(S-iI)^{-1}\|$.
(We refer to \cite{Kato} for more details on the gap metric.)
\end{enumerate}
\section{Hyponormal Operators}\label{sec:hyponormal}

In this section we prove Theorem~\ref{thm:A}. Throughout we use
Proposition~\ref{prop:H-translation} and Janas's inverse theorem
(Theorem~\ref{thm:janas}).
\begin{proposition}\label{prop:H-translation}
If $A$ is densely defined and hyponormal, then $\beta A-\alpha I$ is
hyponormal for all $\alpha,\beta\in\mathbb{C}$ with $\beta\neq0$.
\end{proposition}

\begin{proof}
Multiplication by $\beta\neq0$ clearly preserves hyponormality, so it suffices
to consider $A-\alpha I$. Since $A$ is hyponormal, $D(A-\alpha I)=D(A)\subseteq D(A^*)=D((A-\alpha I)^*)$. For $x\in D(A)$,
we have $\langle Ax,x\rangle=\langle x,A^*x\rangle$. Hence
$$
\|(A-\alpha I)x\|^2
-\|(A^*-\overline{\alpha}I)x\|^2
=\|Ax\|^2-\|A^*x\|^2,
$$
because the cross terms cancel and the scalar terms are identical. Since
$A$ is hyponormal, the right-hand side is nonnegative. Thus
$A-\alpha I$ is hyponormal.
\end{proof}

\begin{theorem}\label{thm:hypoeqvlnt}
Let $T\in \mathcal C(H)$ be densely defined and $\lambda \in \rho(T)\setminus \mathbb{R}$. Then the following are equivalent.
\begin{enumerate}
\item $T$ is hyponormal;
\item $R_{\lambda}(T)$ is hyponormal;
\item $W_{\lambda}(T)$ is hyponormal.
\end{enumerate}
\end{theorem}

\begin{proof}
Suppose first that $T$ is hyponormal. By
Proposition~\ref{prop:H-translation},
$A:=T-\lambda I$ is hyponormal. Since $\lambda\in\rho(T)$, $A$ is one-to-one and onto
$H$, and $A^{-1}=R_\lambda(T)$ is bounded. Theorem~\ref{thm:janas} gives
that $R_\lambda(T)$ is hyponormal.

If $R_{\lambda}(T)$ is hyponormal, then $W_{\lambda}(T)=I+(\lambda-\overline{\lambda})R_{\lambda}(T)$ is hyponormal by Proposition~\ref{prop:H-translation}.

Next, assume that $W_\lambda(T)$ is hyponormal and set
$A:=W_\lambda(T)-I.$ By Proposition~\ref{prop:H-translation}, $A$ is hyponormal. From
\eqref{eq:basic},
$A=(\lambda-\overline{\lambda})R_\lambda(T)$. Since $R_\lambda(T)$ is injective, $\operatorname{Ker}(A)=\{0\}$. Moreover, by Proposition~\ref{prop:recovery},
$\operatorname{Ran}(A)=(\lambda-\overline{\lambda})D(T)$, and therefore $\overline{\operatorname{Ran}(A)}=H$,
because $D(T)$ is dense. Theorem~\ref{thm:janas} now implies that
$A^{-1}$ is hyponormal.

Finally, $A^{-1}=\frac{1}{\lambda-\overline{\lambda}}(T-\lambda I)$, so $T=\lambda I+(\lambda-\overline{\lambda})A^{-1}$,
and $T$ is hyponormal by Proposition~\ref{prop:H-translation}.
\end{proof}

\begin{corollary}\label{cor:H-one-point}
Let $T\in\mathcal C(H)$ be densely defined with
$\rho(T)\setminus\mathbb R\neq\varnothing$. The following assertions are
equivalent:
\begin{enumerate}[label=(\roman*)]
\item \label{bddhypocond1}$T$ is hyponormal;
\item \label{bddhypocond2}$W_\lambda(T)$ is hyponormal for one
      $\lambda\in\rho(T)\setminus\mathbb R$;
\item \label{bddhypocond3}$W_\mu(T)$ is hyponormal for every
      $\mu\in\rho(T)\setminus\mathbb R$.
\end{enumerate}
\end{corollary}

\begin{proof}
The equivalence of \ref{bddhypocond1} and \ref{bddhypocond2} follows from
Theorem~\ref{thm:hypoeqvlnt}. If \ref{bddhypocond1} holds, the same theorem applied
at every nonreal resolvent point gives \ref{bddhypocond3}. Clearly \ref{bddhypocond3} implies
\ref{bddhypocond2}.
\end{proof}

\begin{corollary}\label{prop:norm-formula}
Let $T\in \mathcal C(H)$ be densely defined and
$\lambda\in\rho(T)\setminus\mathbb R$. Then
$$ \|W_\lambda(T)-I\|
 =
 2|\operatorname{Im}\lambda|\,
 \|(T-\lambda I)^{-1}\|.$$
If $T$ is hyponormal, then
\begin{equation}\label{eq:resolvent-norm}
\|(T-\nu I)^{-1}\|=\frac{1}{\operatorname{dist}(\nu,\sigma(T))}
\qquad\text{for every }\nu\in\rho(T);
\end{equation}
in particular,
$$ \|W_\lambda(T)-I\|
 =
 \frac{2|\operatorname{Im}\lambda|}
 {\operatorname{dist}(\lambda,\sigma(T))}.
$$
\end{corollary}

\begin{proof}
The first formula follows from \eqref{eq:basic}. Let $T$ be hyponormal and
$\nu\in\rho(T)$. By Proposition~\ref{prop:H-translation}, $T-\nu I$ is
hyponormal, and by Theorem~\ref{thm:janas}, $R_\nu(T)=(T-\nu I)^{-1}$ is a
bounded hyponormal operator. Bounded hyponormal operators are normaloid,
that is, their norm equals their spectral radius
\cite[Chapter~2, Theorem~3.4]{Xia1983}.
The argument in the proof of Proposition~\ref{prop:spectrum}, with $\lambda$
replaced by $\nu$, gives
$\sigma(R_\nu(T))\setminus\{0\}=\{(z-\nu)^{-1}:z\in\sigma(T)\}$. Note that
$\sigma(T)\neq\varnothing$: otherwise $\sigma(R_\nu(T))\subseteq\{0\}$, and
the normaloid operator $R_\nu(T)$ would be $0$, which is impossible. Hence
$$
\|(T-\nu I)^{-1}\|=r\bigl(R_\nu(T)\bigr)
=\sup_{z\in\sigma(T)}\frac{1}{|z-\nu|}
=\frac{1}{\operatorname{dist}(\nu,\sigma(T))}.
$$
Taking $\nu=\lambda$ and using the first formula gives the last identity.
\end{proof}

\begin{remark}
For bounded hyponormal operators, \eqref{eq:resolvent-norm} is
\cite[Chapter~2, Corollary~3.6]{Xia1983}; Corollary~\ref{prop:norm-formula}
extends it to closed hyponormal operators.
\end{remark}

\begin{example}
Let $H=L^2(\mathbb R)$ and let $T$ be the multiplication operator defined by
\[
    (Tf)(x)=(x-i)f(x),\; \text{for all}\; f\in L^2(\mathbb{R})
\]
with domain
\[
    D(T)=\{f\in L^2(\mathbb R):(x-i)f(x)\in L^2(\mathbb R)\}.
\]
Then $T$ is densely defined, closed, unbounded and normal. It is easy to see that
\[
    \sigma(T)=\{x-i:x\in\mathbb R\}.
\]
In particular, $-i\in\sigma(T)$, so the classical Cayley transform
\[
    C(T)=(T-iI)(T+iI)^{-1}
\]
is not defined (in this convention, it requires $-i\in\rho(T)$).

Choose $\lambda=2i$. Since $2i\notin\sigma(T)$, we have $2i\in\rho(T)$.
The generalized Cayley transform is the multiplication operator
\[
    W_{2i}(T)=(T+2iI)(T-2iI)^{-1},
\]
which corresponds to multiplication by
$    m(x)=\frac{x+i}{x-3i}.$
Indeed,
\[
    |m(x)|^2=\frac{x^2+1}{x^2+9}\leq 1,\;\text{for all}\; x\in\mathbb R.
\]
Thus $W_{2i}(T)$ is bounded, normal, and $\|W_{2i}(T)\|=\displaystyle \sup_{x\in \mathbb R}|m(x)|=1$.
\end{example}

\begin{example}
Let $S$ be the unilateral shift on $\ell^2(\mathbb N_0)$, defined by
\[
    Se_n=e_{n+1},\; \text{for all}\; n\geq0.
\]
It is well known that $S$ is hyponormal and $\sigma(S)=\overline{\mathbb D}$.
Since $-i\in\overline{\mathbb D}=\sigma(S)$, the classical Cayley transform
\[
    C(S)=(S-iI)(S+iI)^{-1}
\]
is not defined.

On the other hand, $2i\notin\overline{\mathbb D}$, so $2i\in\rho(S)$.
Consequently,
\[
    W_{2i}(S)=(S+2iI)(S-2iI)^{-1}
\]
is well-defined and bounded. By Theorem~\ref{thm:hypoeqvlnt},
$W_{2i}(S)$ is hyponormal.
\end{example}

\begin{example}
Let $S$ be the unilateral shift on $\ell^2(\mathbb N_0)$, and let $M$
be the self-adjoint diagonal operator on a second copy of
$\ell^2(\mathbb N_0)$ given by
\[
    Me_n=(n+3)e_n,\;\text{for all}\; n\geq0,
\]
with domain
\[
    D(M)=\left\{(x_n)\in\ell^2(\mathbb N_0):
    \sum_{n=0}^\infty(n+3)^2|x_n|^2<\infty\right\}.
\]
Define $T=S\oplus M$ on $H=\ell^2(\mathbb N_0)\oplus\ell^2(\mathbb N_0)$, with domain $D(T)=\ell^2(\mathbb N_0)\oplus D(M)$.
Then $T$ is densely defined and closed. Since $S$ is hyponormal and $M$
is self-adjoint, $T$ is hyponormal. It is unbounded because $M$ is
unbounded, and it is non-normal because $S$ is not normal.

The spectrum of a direct sum of these operators is
\[
    \sigma(T)=\sigma(S)\cup\sigma(M)
    =\overline{\mathbb D}\cup\{3,4,5,\ldots\}.
\]
In particular, $-i\in\sigma(T)$, so the classical Cayley transform
$C(T)=(T-iI)(T+iI)^{-1}$ is not defined.

However, $2i\notin\sigma(T)$. Thus $2i\in\rho(T)$,
and the generalized Cayley transform
\[
    W_{2i}(T)=(T+2iI)(T-2iI)^{-1}
\]
is well-defined and bounded. Moreover, it is hyponormal by
Theorem~\ref{thm:hypoeqvlnt}.
\end{example}

The next proposition produces unbounded examples from bounded ones. It
extends Proposition~\ref{prop:recovery}(\ref{inversetransform}) to the case
where $T^{-1}$ is unbounded.

\begin{proposition}\label{prop:inverse-unbounded}
Let $T\in\mathcal B(H)$ be injective with dense range, and let
$S:=T^{-1}$ with $D(S)=\operatorname{Ran}(T)$. Then
\begin{enumerate}
\item\label{invspec1} $S$ is densely defined and closed, and $0\in\rho(S)$. Moreover,
$S$ is unbounded if and only if $0\in\sigma(T)$.
\item\label{invspec2} For $\lambda\in\mathbb C\setminus\{0\}$, we have $\lambda\in\rho(S)$ if and only if
$1/\lambda\in\rho(T)$, and in that case
\[
(S-\lambda I)^{-1}=T(I-\lambda T)^{-1}.
\]
\item\label{invspec3} If $\lambda\in\rho(S)\setminus\mathbb R$, then
\[
W_\lambda(S)=(I-\overline\lambda T)(I-\lambda T)^{-1}
=\frac{\overline\lambda}{\lambda}\,W_{1/\lambda}(T).
\]
\item\label{invspec4} If $T$ is hyponormal, then $S$ is hyponormal.
\end{enumerate}
\end{proposition}

\begin{proof}
Proof of (\ref{invspec1}): It is clear that $T^{-1}$ is closed, and
$D(S)=\operatorname{Ran}(T)$ is dense. Since $S:\operatorname{Ran}(T)\to H$ is
bijective with inverse $T\in\mathcal B(H)$, we have $0\in\rho(S)$. If $S$ were
bounded, then, being closed and densely defined, it would be defined on all
of $H$, so $\operatorname{Ran}(T)=H$ and $T$ would be invertible. 

Conversely, if
$0\in\rho(T)$ then $S=T^{-1}\in\mathcal B(H)$.

Proof of (\ref{invspec2}): For $y\in H$ we have $Ty\in D(S)$ and $(S-\lambda I)Ty=(I-\lambda T)y$, that is,
\[
(S-\lambda I)T=I-\lambda T=-\lambda\bigl(T-\tfrac1\lambda I\bigr).
\]
If $1/\lambda\in\rho(T)$, then $I-\lambda T$ is invertible in $\mathcal B(H)$.
Since $T:H\to D(S)$ is bijective, $S-\lambda I:D(S)\to H$ is bijective with
inverse $T(I-\lambda T)^{-1}$, which is bounded. Conversely, if $\lambda\in\rho(S)$, then
$I-\lambda T=(S-\lambda I)T$ has the inverse
$S(S-\lambda I)^{-1}=I+\lambda(S-\lambda I)^{-1}\in\mathcal B(H)$, so $1/\lambda\in\rho(T)$.

Proof of (\ref{invspec3}): By (\ref{invspec2}) and \eqref{eq:basic},
\[
W_\lambda(S)=I+(\lambda-\overline\lambda)T(I-\lambda T)^{-1}
=\bigl(I-\lambda T+(\lambda-\overline\lambda)T\bigr)(I-\lambda T)^{-1}
=(I-\overline\lambda T)(I-\lambda T)^{-1}.
\]
Since $I-\overline\lambda T=-\overline\lambda(T-\tfrac1{\overline\lambda}I)$ and
$I-\lambda T=-\lambda(T-\tfrac1\lambda I)$, and $\overline{1/\lambda}=1/\overline\lambda$,
the second equality follows from the definition of $W_{1/\lambda}(T)$.

Proof of (\ref{invspec4}): This follows by \cite[Proposition~1(ii)]{Janas1989}.
\end{proof}

\begin{remark}
In the setting of Proposition~\ref{prop:inverse-unbounded}, the point
$0\in\sigma(T)$ corresponds to the point at infinity of $\widehat\sigma(S)$.
This is consistent with \eqref{eq:intro-spec}, because
$\phi_\lambda(1/z)=\frac{\overline\lambda}{\lambda}\,\phi_{1/\lambda}(z)$ for
$z\neq0$, and $\frac{\overline\lambda}{\lambda}\,\phi_{1/\lambda}(0)=1=\phi_\lambda(\infty)$.
\end{remark}

\begin{example}[Inverse of a bounded hyponormal weighted shift]
Let $S_w$ be the operator of Example~\ref{ex:weighted-shift}, and put
$T:=S_w^{-1}$. Then $T\in\mathcal B(H)$ is the backward weighted shift
$Te_{n+1}=w_n^{-1}e_n$ with $\|T\|=\sup_n w_n^{-1}=1$, and $T$ is injective with dense range
$D(S_w)$. Since $S_w$ is unbounded, $0\in\sigma(T)$ by
Proposition~\ref{prop:inverse-unbounded}(1). Moreover, $T$ is hyponormal by
Theorem~\ref{thm:janas}, being the inverse of the hyponormal operator $S_w$
(equivalently, $T^*$ is a forward weighted shift with decreasing weights
$w_n^{-1}$, hence co-hyponormal).

Take $\lambda=i/2\in\rho(S_w)$. Then $1/\lambda=-2i\in\rho(T)$ since $\|T\|=1<2$, and
Proposition~\ref{prop:inverse-unbounded}(3) gives
\[
W_{i/2}(S_w)=\frac{-i/2}{i/2}\,W_{-2i}(T)=-(T-2iI)(T+2iI)^{-1}
=-I+4i\,(T+2iI)^{-1},
\]
where $(T+2iI)^{-1}$ is given by a norm-convergent Neumann series in $T$.
Thus $W_{i/2}(S_w)$ is an explicit bounded hyponormal operator, being a
unimodular multiple of the bounded hyponormal operator $W_{-2i}(T)$, in agreement with
Theorem~\ref{thm:hypoeqvlnt}. In contrast, the classical Cayley transform of
$S_w$ is not defined, since $-i\in\sigma(S_w)$.
\end{example}

\section{Putnam, Berger--Shaw and Stampfli-type results}\label{sec:main}

In this section we combine Theorem~\ref{thm:hypoeqvlnt} with the spectral
mapping \eqref{eq:projective-spectrum} to transfer the results on bounded
hyponormal operators recalled in Section~\ref{sec:prelim}.

\subsection{Stampfli's resolvent growth condition}

\begin{corollary}
\label{cor:H-G1}
If $T\in \mathcal{C}(H)$ is hyponormal and
$\lambda\in\rho(T)\setminus\mathbb R$, then
$$
\|(W_\lambda(T)-\mu I)^{-1}\|=
\frac{1}{\operatorname{dist}(\mu,\sigma(W_\lambda(T)))}
=\dfrac{1}{\operatorname{dist}(\mu, \phi_{\lambda}(\widehat{\sigma}(T)))}, \text{ for all }
\mu\notin\sigma(W_\lambda(T)).
$$
\end{corollary}

\begin{proof}
By Theorem~\ref{thm:hypoeqvlnt}, $W_\lambda(T)$ is a bounded
hyponormal operator, so the first equality holds by
\cite[Chapter~2, Corollary~3.6]{Xia1983}. (Alternatively, \eqref{eq:G1-prelim}
gives ``$\le$'', and for every bounded operator $A$ and $\mu\in\rho(A)$ the
spectral mapping theorem gives
$\|(A-\mu I)^{-1}\|\ge r\bigl((A-\mu I)^{-1}\bigr)=1/\operatorname{dist}(\mu,\sigma(A))$.)
The second equality follows from Proposition~\ref{prop:spectrum}.
\end{proof}

\begin{remark}
The corresponding statement for $T$ itself is \eqref{eq:resolvent-norm} in
Corollary~\ref{prop:norm-formula}.
\end{remark}

\subsection{Thin spectra and normality}

We next transfer Stampfli's thin-spectrum normality theorem, item~(ii) in
Section~\ref{sec:prelim}.

\begin{theorem}[Smooth Jordan-arc criterion]
\label{thm:H-smooth-arc}
Let $T\in \mathcal C(H)$ be hyponormal and
$\lambda\in\rho(T)\setminus\mathbb R$. Suppose that
$\phi_\lambda(\widehat{\sigma}(T))$
is contained in a smooth Jordan arc. Then $T$ is normal.
\end{theorem}

\begin{proof}
By Theorem~\ref{thm:hypoeqvlnt},
$W_\lambda(T)$ is bounded hyponormal. By the  spectral mapping
formula (\ref{eq:projective-spectrum}), $\sigma(W_\lambda(T))=\phi_\lambda(\widehat{\sigma}(T))$,
so the spectrum of $W_\lambda(T)$ is contained in a smooth Jordan arc.
Stampfli's theorem therefore gives that $W_\lambda(T)$ is normal. Hence, by Theorem~\ref{thm:normaleqvlnt} $T$ is normal.
\end{proof}

\begin{corollary}\label{cor:H-finite} Let $T\in \mathcal C(H)$ be hyponormal. If
$\widehat{\sigma}(T)$ is finite, then $T$ is normal. In particular, $T$ is
bounded.
\end{corollary}

\begin{proof}
If $\widehat{\sigma}(T)$ is finite, then so is $\sigma(T)$, hence
$\rho(T)\setminus\mathbb R\neq\varnothing$. Let $\lambda \in \rho(T)\setminus\mathbb R$. Then $\phi_\lambda(\widehat{\sigma}(T))$ is a finite subset of $\mathbb C$, hence
is contained in a smooth Jordan arc. By Theorem~\ref{thm:H-smooth-arc}, $T$ must be normal.
A normal operator with finite spectrum is bounded, since $T=\int_{\sigma(T)}z\,dE_T(z)$
and the function $f(z)=z$ for all $z\in \sigma(T)$ is bounded on the finite set $\sigma(T)$ and $f(T)=T$.
\end{proof}

\subsection{Putnam's area inequality}

\begin{theorem}[Putnam-type inequality]
\label{thm:H-Putnam}
Let $T\in \mathcal C(H)$ be  hyponormal and
$\lambda\in\rho(T)\setminus\mathbb R$. Then
$$
\|R_\lambda(T)^*R_\lambda(T)
-
R_\lambda(T)R_\lambda(T)^*\|
\leq
\frac{\operatorname{Area}(\sigma(W_\lambda(T)))}
{\pi|\lambda-\overline{\lambda}|^2}
=
\frac{
\operatorname{Area}\bigl(\phi_\lambda(\widehat{\sigma}(T))\bigr)
}
{\pi|\lambda-\overline{\lambda}|^2}.
$$
\end{theorem}

\begin{proof}
Put $c=\lambda-\overline{\lambda}$ and $R_\lambda=R_\lambda(T)$. By
\eqref{eq:basic}, $W_\lambda(T)=I+cR_\lambda$. Therefore
\begin{equation}\label{eq:selfcommutator}
\begin{aligned}
W_\lambda(T)^*W_\lambda(T)
-
W_\lambda(T)W_\lambda(T)^*
&=
(I+\overline c R_\lambda^*)
(I+cR_\lambda)\\
&\quad-
(I+cR_\lambda)
(I+\overline cR_\lambda^*)\\
&=
|c|^2(R_\lambda^*R_\lambda-R_\lambda R_\lambda^*).
\end{aligned}
\end{equation}
Since $T$ is hyponormal, Theorem~\ref{thm:hypoeqvlnt} gives that
$W_\lambda(T)$ is bounded hyponormal. Applying Putnam's inequality
\eqref{eq:putnam-prelim} to $W_\lambda(T)$ and dividing by $|c|^2$ gives
the estimate. The equality follows from \eqref{eq:projective-spectrum}.
\end{proof}

The bound can be expressed intrinsically in terms of $\sigma(T)$.

\begin{corollary}\label{cor:H-Putnam-intrinsic}
Let $T\in \mathcal C(H)$ be hyponormal and $\lambda\in\rho(T)\setminus\mathbb R$. Then
\[
\|R_\lambda(T)^*R_\lambda(T)-R_\lambda(T)R_\lambda(T)^*\|
\le\frac{\operatorname{Area}(\phi_\lambda(\sigma(T)))}{4\pi(\operatorname{Im}\lambda)^2}
=\frac1\pi\int_{\sigma(T)}\frac{dA(z)}{|z-\lambda|^4}.
\]
\end{corollary}

\begin{proof}
Since $\phi_\lambda(\widehat\sigma(T))$ differs from $\phi_\lambda(\sigma(T))$
by at most the point $1$, the two sets have the same area, and
$|\lambda-\overline\lambda|^2=4(\operatorname{Im}\lambda)^2$; so the
inequality is Theorem~\ref{thm:H-Putnam}. The map $\phi_\lambda$ is
holomorphic and injective on $\mathbb C\setminus\{\lambda\}$ with
$|\phi_\lambda'(z)|^2=4(\operatorname{Im}\lambda)^2/|z-\lambda|^4$, so the
change of variables formula gives
$\operatorname{Area}(\phi_\lambda(\sigma(T)))
=4(\operatorname{Im}\lambda)^2\int_{\sigma(T)}|z-\lambda|^{-4}\,dA(z)$.
The integral is finite because $\operatorname{dist}(\lambda,\sigma(T))>0$.
\end{proof}

\begin{remark}[A direct route via the resolvent]\label{rem:direct-route}
Corollary~\ref{cor:H-Putnam-intrinsic} can also be obtained without the transform.
By Theorem~\ref{thm:janas}, $R_\lambda(T)$ is a bounded hyponormal operator, and by
the proof of Proposition~\ref{prop:spectrum},
$\sigma(R_\lambda(T))\setminus\{0\}=\{(z-\lambda)^{-1}:z\in\sigma(T)\}$. The map
$z\mapsto(z-\lambda)^{-1}$ is holomorphic and injective on
$\mathbb C\setminus\{\lambda\}$ with $|\dfrac{d}{dz}\,(z-\lambda)^{-1}|^2=|z-\lambda|^{-4}$,
so Putnam's inequality \eqref{eq:putnam-prelim} applied to $R_\lambda(T)$ gives the
same bound. The same remark applies to Theorem~\ref{thm:H-BS} and to
Theorem~\ref{thm:zero-area-unbounded}. We have chosen to work with $W_\lambda(T)$
because its spectrum is the M\"obius image of $\widehat\sigma(T)$, with the point at
infinity corresponding to $1$, and because its metric properties
(Proposition~\ref{prop:range-of-transform} and Theorem~\ref{thm:normaleqvlnt}) are
what we use to show that the estimates are sharp.
\end{remark}

\subsection{Berger--Shaw trace-class transfer}

\begin{theorem}[Berger--Shaw-type inequality]
\label{thm:H-BS}
Let $T\in \mathcal C(H)$ be hyponormal and
$\lambda\in\rho(T)\setminus\mathbb R$. Assume that
$W_\lambda(T)$ is rationally $m$-cyclic. Then
$$
R_\lambda(T)^*R_\lambda(T)
-
R_\lambda(T)R_\lambda(T)^*
\in  \mathcal S_1(H)
$$
and
$$
\operatorname{tr}\left(
R_\lambda(T)^*R_\lambda(T)
-
R_\lambda(T)R_\lambda(T)^*
\right)
\leq
\frac{m\operatorname{Area}(\sigma(W_\lambda(T)))}{\pi|\lambda-\overline{\lambda}|^2}
=\frac{m}{\pi}\int_{\sigma(T)}\frac{dA(z)}{|z-\lambda|^4}.
$$
\end{theorem}

\begin{proof}
By Theorem~\ref{thm:hypoeqvlnt}, $W_\lambda(T)$ is bounded
hyponormal. The assumed rational $m$-cyclicity therefore allows us to
apply \eqref{eq:berger-shaw-prelim}:
$$
W_\lambda(T)^*W_\lambda(T)
-
W_\lambda(T)W_\lambda(T)^*
\in  \mathcal S_1(H)
$$
and
$$
\operatorname{tr}\bigl(
W_\lambda(T)^*W_\lambda(T)
-
W_\lambda(T)W_\lambda(T)^*
\bigr)
\leq
\frac{m}{\pi}\operatorname{Area}(\sigma(W_\lambda(T))).
$$
The identity \eqref{eq:selfcommutator} then gives both the trace-class
assertion and the estimate, and the equality on the right follows as in the
proof of Corollary~\ref{cor:H-Putnam-intrinsic}.
\end{proof}

\subsection{Zero-area spectrum}

\begin{theorem}[Zero-area criterion]\label{thm:zero-area-unbounded}
Let $T\in \mathcal C(H)$ be hyponormal. If
$$
\operatorname{Area}(\sigma(T))=0,
$$
then $T$ is normal. Equivalently, if
$\operatorname{Area}(\phi_\lambda(\widehat{\sigma}(T)))=0$ for some
$\lambda\in\rho(T)\setminus\mathbb R$, then $T$ is normal.
\end{theorem}

\begin{proof}
Since the planar Lebesgue measure of $\sigma(T)$ is zero, we can choose $\lambda\in\rho(T)\setminus\mathbb R$. Then $W_\lambda(T)$ is bounded and hyponormal by Theorem~\ref{thm:hypoeqvlnt}.  For $z,w\in\sigma(T)$, we have
$$
|\phi_\lambda(z)-\phi_\lambda(w)|
=
\frac{|\lambda-\overline{\lambda}|\,|z-w|}
{|z-\lambda|\,|w-\lambda|}.
$$
Since $\sigma(T)$ is closed and $\lambda\in\rho(T)$, there exists $\delta>0$ such
that
$$
|z-\lambda|\geq\delta,\text{ for all }z\in\sigma(T).
$$
It follows that $\phi_\lambda$ is Lipschitz on $\sigma(T)$.
Consequently,
$$
\operatorname{Area}(\phi_\lambda(\sigma(T)))=0.
$$

By Corollary~\ref{cor:spectral-mapping},
$$
\sigma(W_\lambda(T))=
\begin{cases}
\phi_\lambda(\sigma(T)),&T\text{ is bounded},\\
\phi_\lambda(\sigma(T))\cup\{1\},&T\text{ is unbounded}.
\end{cases}
$$
Since a singleton has planar Lebesgue measure zero, in either case
$$
\operatorname{Area}(\sigma(W_\lambda(T)))=0.
$$

By Putnam's inequality \eqref{eq:putnam-prelim} applied to $W_{\lambda}(T)$,
we obtain that $W_\lambda(T)$ is normal. Hence, by
Theorem~\ref{thm:normaleqvlnt}, $T$ is normal.

For the equivalent formulation, note that $\phi_\lambda$ is a
diffeomorphism of $\mathbb C\setminus\{\lambda\}$ onto
$\mathbb C\setminus\{1\}$. Hence $\operatorname{Area}(\sigma(T))=0$ if and
only if $\operatorname{Area}(\phi_\lambda(\sigma(T)))=0$, which in turn holds
if and only if $\operatorname{Area}(\phi_\lambda(\widehat{\sigma}(T)))=0$.
\end{proof}

\subsection{Sharpness of Theorems~\ref{thm:B} and~\ref{thm:C}}
We give an example showing that equality can hold in the Putnam- and Berger--Shaw-type inequalities, so these results are sharp.
\begin{example}\label{ex:sharp}
Let $S$ be the unilateral shift on $\ell^2(\mathbb N_0)$ and $\lambda=-i$ (so $\overline\lambda=i$). Then
$\operatorname{Ker}(S-I)=\{0\}$, and $\operatorname{Ker}(S^*-I)=\{0\}$ because the only candidate
$(1,1,1,\dots)$ is not square summable. Hence $S$ satisfies \eqref{eq:range-condition}, and
Proposition~\ref{prop:range-of-transform} gives a unique closed, densely defined operator
\[
T_0:=-iI-2i\,(S-I)^{-1},\qquad D(T_0)=\operatorname{Ran}(S-I),\qquad W_{-i}(T_0)=S .
\]
Its properties are as follows.
\begin{enumerate}
\item $T_0$ is unbounded, since $1\in\sigma(S)=\overline{\mathbb D}$
(Proposition~\ref{prop:range-of-transform}). By
Theorem~\ref{thm:normaleqvlnt}(\ref{symisometry}), $T_0$ is symmetric and maximal
symmetric, since $S$ is an isometry and $\operatorname{Ran}(T_0+iI)=H$. It is not
self-adjoint ($S$ is not unitary), hence not normal. Since $T_0\subseteq T_0^*$ gives
$\|T_0^*x\|=\|T_0x\|$ on $D(T_0)$, $T_0$ is hyponormal.

\item By \eqref{eq:projective-spectrum},
$\sigma(T_0)=\phi_{-i}^{-1}(\overline{\mathbb D}\setminus\{1\})=\{z:\operatorname{Im}z\ge0\}$.
In particular $\operatorname{Area}(\sigma(T_0))=\infty$, so no area estimate in terms of
$\sigma(T_0)$ itself can hold, whereas
\[
\frac1\pi\int_{\sigma(T_0)}\frac{dA(z)}{|z+i|^4}
=\frac1\pi\int_0^\infty\!\!\int_{\mathbb R}\frac{dx\,dy}{\big(x^2+(y+1)^2\big)^2}
=\frac1\pi\int_0^\infty\frac{\pi}{2(y+1)^3}\,dy=\frac14 .
\]
\item Put $R=R_{-i}(T_0)=(S-I)/(-2i)$. By \eqref{eq:selfcommutator},
\[
R^*R-RR^*=\tfrac14\,(S^*S-SS^*)=\tfrac14\,(I-SS^*)=\tfrac14\,e_0\otimes e_0 ,
\]
so $\|R^*R-RR^*\|=\operatorname{tr}(R^*R-RR^*)=\tfrac14$. Note that here $(e_0\otimes e_0)(x)=\langle x,e_0\rangle e_0$ for all $x\in H$ is the rank one operator whose range is spanned by $e_0$.
\end{enumerate}
Since $S$ is rationally $1$-cyclic (with cyclic vector $e_0$), Theorems~\ref{thm:B} and~\ref{thm:C} with $m=1$
give the upper bound $\tfrac14$ for both quantities. Both inequalities are therefore
equalities for $T_0$, and hence Theorems~\ref{thm:B} and~\ref{thm:C} cannot be improved. The extremality is
inherited from $S$, which gives equality in Putnam's inequality:
$\|S^*S-SS^*\|=1=\frac1\pi\operatorname{Area}(\overline{\mathbb D})$.
\end{example}

\begin{remark}
It would be interesting to determine all closed hyponormal operators for which
equality holds in Theorem~\ref{thm:B}.
\end{remark}
\section*{Data Availability Statement}
Data sharing is not applicable to this article as no datasets were generated or analyzed during the current study.
\section*{Declaration of Generative AI and AI-Assisted Technologies}
During the preparation of this manuscript the author used ChatGPT (OpenAI) and
Claude (Anthropic) for language editing, for checking proofs, and for suggestions on
the presentation and on some of the arguments. All suggestions were critically
reviewed, and all results and proofs were verified by the author, who takes full
responsibility for the content of the manuscript.


\begin{thebibliography}{99}

\bibitem{BergerShaw}
C.~A. Berger and B.~I. Shaw,
Selfcommutators of multicyclic hyponormal operators are always trace class,
\emph{Bull. Amer. Math. Soc.} \textbf{79} (1973), 1193--1199.

\bibitem{BirmanSolomyak}
M.~S. Birman and M.~Z. Solomyak,
\emph{Spectral Theory of Self-Adjoint Operators in Hilbert Space},
D.~Reidel Publishing Company, Dordrecht, 1987.

\bibitem{Conway}
J.~B. Conway, \emph{The Theory of Subnormal Operators}, Mathematical Surveys and
Monographs, vol.~36, American Mathematical Society, Providence, RI, 1991.

\bibitem{EngelNagel}
K.-J. Engel and R. Nagel,
\emph{One-Parameter Semigroups for Linear Evolution Equations},
Graduate Texts in Mathematics, vol.~194,
Springer-Verlag, New York, 2000.

\bibitem{Haase}
M. Haase,
\emph{The Functional Calculus for Sectorial Operators},
Operator Theory: Advances and Applications, vol.~169,
Birkh\"auser, Basel, 2006.

\bibitem{JJS}
Z.~J. Jab\l{}o\'nski, I.~B. Jung and J. Stochel, \emph{Unbounded quasinormal operators
revisited}, Integral Equations Operator Theory \textbf{79} (2014), no.~1, 135--149.

\bibitem{Janas1989}
J. Janas,
On unbounded hyponormal operators,
\emph{Ark. Mat.} \textbf{27} (1989), no.~2, 273--281.

\bibitem{Janas1992}
J. Janas,
On unbounded hyponormal operators. II,
\emph{Integral Equations Operator Theory} \textbf{15} (1992), no.~3, 470--478.

\bibitem{Janas1994}
J. Janas,
On unbounded hyponormal operators. III,
\emph{Studia Math.} \textbf{112} (1994), no.~1, 75--82.

\bibitem{Kato}
T. Kato,
\emph{Perturbation Theory for Linear Operators},
2nd ed., Grundlehren der mathematischen Wissenschaften, vol.~132,
Springer, Berlin, 1976.

\bibitem{Kaufman}
W.~E. Kaufman, \emph{Representing a closed operator as a quotient of continuous
operators}, Proc. Amer. Math. Soc. \textbf{72} (1978), no.~3, 531--534.

\bibitem{MartinPutinar}
M. Martin and M. Putinar, \emph{Lectures on Hyponormal Operators}, Operator Theory:
Advances and Applications, vol.~39, Birkh\"auser, Basel, 1989.

\bibitem{Neerven2022}
J. van Neerven,
\emph{Functional Analysis},
Cambridge University Press, Cambridge, 2022.

\bibitem{OtaSch}
S. \^Ota and K. Schm\"udgen, \emph{On some classes of unbounded operators},
Integral Equations Operator Theory \textbf{12} (1989), no.~2, 211--226.

\bibitem{Pazy}
A. Pazy,
\emph{Semigroups of Linear Operators and Applications to Partial Differential Equations},
Applied Mathematical Sciences, vol.~44,
Springer-Verlag, New York, 1983.

\bibitem{Putnam1970}
C.~R. Putnam,
An inequality for the area of hyponormal spectra,
\emph{Math. Z.} \textbf{116} (1970), 323--330.

\bibitem{ReedSimonI}
M. Reed and B. Simon,
\emph{Methods of Modern Mathematical Physics. I: Functional Analysis},
revised and enlarged ed.,
Academic Press, New York, 1980.

\bibitem{Rudin}
W. Rudin,
\emph{Functional Analysis},
2nd ed.,
McGraw-Hill, New York, 1991.

\bibitem{Samuelsson2006}
H.~Samuelsson,
Multidimensional Cayley transforms and tuples of unbounded operators,
\emph{J. Operator Theory} \textbf{56} (2006), no.~2, 317--342.

\bibitem{Schmudgen}
K. Schm\"udgen,
\emph{Unbounded Self-Adjoint Operators on Hilbert Space},
Graduate Texts in Mathematics, vol.~265,
Springer, Dordrecht, 2012.

\bibitem{Simon2005}
B. Simon,
\emph{Trace Ideals and Their Applications},
2nd ed., Mathematical Surveys and Monographs, vol.~120,
American Mathematical Society, Providence, RI, 2005.

\bibitem{Stampfli1965}
J.~G. Stampfli,
Hyponormal operators and spectral density,
\emph{Trans. Amer. Math. Soc.} \textbf{117} (1965), 469--476.

\bibitem{StSz1}
J. Stochel and F.~H. Szafraniec, \emph{On normal extensions of unbounded operators.~I},
J. Operator Theory \textbf{14} (1985), no.~1, 31--55.

\bibitem{StSz2}
J. Stochel and F.~H. Szafraniec, \emph{On normal extensions of unbounded
operators.~II}, Acta Sci. Math. (Szeged) \textbf{53} (1989), no.~1--2, 153--177.

\bibitem{SzNF}
B. Sz.-Nagy, C. Foia\c{s}, H. Bercovici and L. K\'erchy, \emph{Harmonic Analysis of
Operators on Hilbert Space}, 2nd ed., Universitext, Springer, New York, 2010.

\bibitem{Weidmann}
J. Weidmann,
\emph{Linear Operators in Hilbert Spaces},
Graduate Texts in Mathematics, vol.~68,
Springer-Verlag, New York, 1980.

\bibitem{Xia1983}
D. Xia,
\emph{Spectral Theory of Hyponormal Operators},
Operator Theory: Advances and Applications, vol.~10,
Birkh\"auser, Basel, 1983.
\end{thebibliography}
\end{document}